\documentclass[12pt]{amsart}

\usepackage{amsfonts}
\usepackage{amssymb}
\usepackage{graphicx}
\usepackage{pb-diagram}
\usepackage{epstopdf}
\usepackage{amsmath,amsfonts,amsthm,enumerate,amscd,latexsym}
\usepackage{bbm}
\usepackage[mathscr]{eucal}
\usepackage{epsfig,epsf,xypic,epic}

\usepackage{amsmath}
\usepackage[colorlinks=true, allcolors=blue]{hyperref}
\usepackage{tikz-cd}
\usepackage{amssymb}
\usepackage{xcolor}
\usepackage{mathrsfs}
\usepackage{enumitem}
\usepackage{physics} %abs and norm 
\usepackage{subcaption} % subfigure 환경과 개별 그림 캡션
\usepackage{svg}

\newtheorem{thm}{Theorem}[section]
\newtheorem{lemma}[thm]{Lemma}

\newtheorem{proposition}[thm]{Proposition}
\newtheorem{definition}[thm]{Definition}
\newtheorem{example}[thm]{Example}
\newtheorem{remark}[thm]{Remark}
\newtheorem{conjecture}[thm]{Conjecture}

\newcommand{\tranversecap}{\cap\kern-0.7em|\kern0.7em}

\newcommand{\cee}{\mathcal{E}}

\newcommand{\css}{\mathcal{S}}

\newcommand{\C}{\mathbb{C}}
\newcommand{\Z}{\mathbb{Z}}

\newcommand{\bcc}{\mathbb{C}}

\newcommand{\brr}{\mathbb{R}}

\newcommand{\bzz}{\mathbb{Z}}

\newcommand{\lcm}{\operatorname{lcm}}
\newcommand{\wind}{\operatorname{wind}}
\newcommand{\gcm}{\operatorname{gcm}}

\title[A symplectic approach to the Monodromy conjecture]{A symplectic approach to the Monodromy conjecture for irreducible curve singularities}
\author[Cho]{Cheol-Hyun Cho}
\address{Department of Mathematics \\ Postech \\77 Cheongam-Ro. Nam-Gu.\\ Pohang \\Gyungbuk 37673\\ Korea}
\email{chocheol@postech.ac.kr}
 \author[Ryu]{Jiyeon Ryu}
\address{Department of Mathematical Sciences\\ Seoul National University\\ San 56-1, Shinrimdong\\ Gwanakgu \\Seoul 08826\\ Korea}
\email{rryuryuji@gmail.com}

\date{\today}
\begin{document}

\begin{abstract}
Monodromy conjecture for a singularity relates poles of the topological zeta function with  monodromy eigenvalues of the homology of the Milnor fiber, and also with the roots of the Bernstein-Sato polynomial.
We formulate a symplectic monodromy conjecture for isolated singularities in the case of simple poles, and prove it in the case of irreducible isolated plane curve singularities.
Original conjecture was proved by Loeser in 1988 for general plane curves, and our new proof is based on geometric ideas such as graded Lagrangian submanifolds,  geometric vanishing cycles  and the Maslov index formula of holomorphic curves with Lagrangian boundary conditions.
\end{abstract}

\maketitle
%\tableofcontents
\date{\today}
\section{Introduction}
Monodromy conjecture is a fascinating problem in singularity theory that suggests surprising relations between number theory, analysis, geometry, and topology.  Igusa \cite{igusa88} formulated  an original version of the conjecture, relating the poles of a p-adic zeta function with the eigenvalues of the monodromy as well as the root of Bernstein-Sato polynomial. The monodromy conjecture has been generalized by Denef and Loeser for   topological zeta function in \cite{denef1992caracteristiques} and for motivic zeta function in \cite{Loemotivic}. These versions of conjectures are related to each other, and the p-adic and motivic versions are known to be more complicated than the topological one.

Let us introduce the precise conjecture for  topological zeta function. We will only consider the local version at the origin in this paper,
and hence the term local will be omitted most of the times.
Let $f$ be a non-constant polynomial in $\bcc[z_1,\dots,z_n]$ for $n \geq 2$.
Let $\pi\colon X\rightarrow \bcc^n$ be an embedded resolution of $\{f=0\}$ given by Hironaka's theorem.
Then $\pi^{-1}(\{f=0\})=\bigcup_{j\in\cee\cup\css}E_j$  is a simple normal crossing divisor, where $\cee$, $\css$ are index sets of exceptional divisors and strict transforms.    Such resolution is achieved through a finite sequence of blowing-ups. 
For each $E_j$, one associates
$N_j$, the \textit{multiplicity of $f$ along $E_j$} and $\nu_j$,  the \textit{log discrepancy along $E_j$}, respectively. These numerical data $(N_j,\nu_j)$ are defined by the following:
$$\mathrm{div}(f \circ \pi)= \sum_{j \in \cee\cup\css} N_j E_j \;\;\; \textrm{and}\;\;\; 
\mathrm{div}(\pi^*(dz_1\wedge \cdots \wedge dz_n))=  \sum_{j \in  \cee\cup\css} (\nu_j-1) E_j.$$
We will also use the notation $(N_E, \nu_E)$ for a specific divisor $E$ for convenience.
 
For a subset $I \subset \cee\cup\css$, we denote  $E_I = \cap_{i \in I} E_i$, and $E_I^\circ = E_I \setminus \bigcup_{k \notin I}E_k$. The (local) \textit{topological zeta function} is defined as follows:
$$Z_{\text{top},f}(s):=\sum_{I\subset  \cee\cup\css}\chi(E^\circ_I \cap \pi^{-1}(0))\prod_{i\in I}\frac{1}{\nu_i+N_is}$$
The topological zeta function is independent of the choice of an embedded resolution (\cite{denef1992caracteristiques}).

Considering a small ball $B_\epsilon$ around the origin, 
one can define the (local) Milnor fiber $M = f^{-1}(0) \cap B_\epsilon(0)$ for $ 0 < t \ll \epsilon \ll 1$, and the monodromy map on $H_*(M,\mathbb{C})$. Monodromy conjecture concerns the eigenvalues of this monodromy map.

On the other hand, (local) Bernstein-Sato polynomial $b_f$ is defined to be the minimal monic polynomial that admits
an identity $P(s) f^{s+1} = b_f f^s$  for some differential operator $P(s)$ on a neighborhood of origin in $\mathbb{C}^n$  with coefficient in $\mathbb{C}[s]$.

Now, monodromy conjecture relates the above three seemingly unrelated notions.
\begin{conjecture}\label{conj0}[Monodromy conjecture]
 If $s_0$ is a pole of $Z_{\text{top},f}$, then
\begin{enumerate}
\item(Standard)  $e^{2\pi i s_0}$ is a  monodromy eigenvalue of $f$.
\item(Strong) $s_0$ is a root of a Bernstein-Sato polynomial $b_f$.
\end{enumerate}
\end{conjecture}
Kashiwara \cite{Kvanishing} and Malgrange \cite{Mal83} have shown that if $s_0$ is a root of $b_f$, then
$e^{2\pi i s_0}$ is a monodromy eigenvalue and each such eigenvalue is also obtained in this way.
Hence, strong version implies the standard version.

There have been numerous publications for this conjecture and let us mention only some of them.
For the $n=2$ case, the p-adic strong version was proved by Loeser \cite{Loe} and together with the result of Veys \cite{Veys},  
topological strong version and hence the standard version follows.
For the $n=3$ case, the standard version is proved for several families of polynomials by \cite{rodrigues2001holomorphy}, \cite{bartolo2002monodromy}, \cite{lemahieu2009zeta}, and \cite{lemahieu2011monodromy}.
In general dimensions, strong or standard versions for polynomials that are Newton non-degenerate in various senses \cite{Loe90}, hyperplane arrangements \cite{bud11}, semi-quasi homogeneous \cite{bla23}, log generic ones \cite{bud22} have been solved.  Recently, the strong version for higher order poles was addressed in \cite{estrov}.
We refer readers to the excellent survey of Veys \cite{veysintro} for more details and references therein.

A conceptual understanding of this conjecture remains elusive.  The current paper does not provide an answer; rather, it aims to suggest a possible connection to   symplectic geometry.   We find that in the case of isolated irreducible plane curve singularities, symplectic geometric ideas can be successfully employed to present a new geometric understanding of the conjecture.  We remark that there has been exciting recent developments that try to relate singularity invariants with symplectic geometry, most notably Arc-Floer conjecture (\cite{BBLN},\cite{McLean_2019},\cite{de2023arc}) and Zariski Conjecture (\cite{BP}), in addition to Fukaya-Seidel category of singularities. 

To state the main results, let us first recall the A'Campo space from \cite{AC2} and \cite{BP}.
Let $\pi:X \to \mathbb{C}^n$ be an embedded resolution of an isolated singularity $f$. A'Campo constructed a topologically locally trivial fibration
$f_A: A \to \mathbb{D}_{\mathrm{log}}$ where $ \mathbb{D}_{\mathrm{log}}$ is the real oriented blowup of $\mathbb{D}_\delta$ at the origin,
whose restriction to a positive radius agrees with the original Milnor fibration for a sufficiently small disk $\mathbb{D}_\delta$. Fern\'andez de Bobadilla-Pe\l ka \cite{BP} constructed a symplectic version of A'Campo's fibration, which provides the radius zero model of Milnor fibration.
This radius-zero construction is important, because the dynamical properties of the symplectic monodromy $\rho$
are the same as those of topological monodromy map constructed by A'Campo. More precisely, the Milnor fiber $M$ and the monodromy $\rho$ can be chosen so that $M$ is a Liouville domain, in particular a symplectic manifold ($M, \omega = d\lambda_M$), and $\rho$ is an exact symplectomorphism. The triple $(M,\lambda_M,\rho)$ is also called an \textit{abstract contact open book}.  
The Milnor fiber $M$ in this paper comes from the radius zero  model and $M$ is isotopic to the Milnor fiber in the tube $f^{-1}(t) \cap B_\epsilon(0)$ for $0 <t \ll \epsilon \ll 1$ as Liouville manifolds. Hence given a Lagrangian $L \subset M$, we can find $L' \subset f^{-1}(t) \cap B_\epsilon(0)$ related to $L$ under this isotopy.

Now, let $f=f(x,y)$ be an  isolated irreducible plane curve singularity. 
There exists a unique minimal  embedded  resolution of $f$,
given by successively blowing up the point where the strict transform meets the exceptional divisor.
Its resolution graph is a graph whose vertices correspond to divisors and each vertex has an assigned value, given by the multiplicity of $f$ at
corresponding divisor. Two vertices are connected by an edge if their corresponding divisors intersect.

A divisor is called {\em rupture divisor} if the valency of the vertex is at least 3.  So rupture divisors meet exactly 3 other divisors in our irreducible case (which may include the strict transform). An exceptional divisor is called {\em leaf} (resp. {\em trunk}) if the corresponding vertex has valency 1 (resp. 2).
Topologically, $E^\circ$ is a  disk, a cylinder or a pair of pants if $E$ is a leaf, trunk, or rupture divisor, and $M_{E}$ is  a $N_E$-fold covering of $E^\circ$ (see \cite{de2023arc} for more details). 
Therefore, the topological zeta function can be easily computed once the embedded resolution is given. 

Poles of  $Z_{\text{top},f,0}$ are characterized by Loeser\cite{Loe} and Veys \cite{Veys} using the properties of numerical data of the resolution.
\begin{thm}\cite{Veys}\label{thm:veys}
We have that $s_0$ is a pole of $Z_{\text{top},f,0}$ if and only if  $$s_0 = 
\begin{cases} 
-\nu_E / N_E & \text{for a rupture divisor } E \text{ with numerical data } (N_E, \nu_E),  \textrm{or}\\
-1 & \text{corresponding to the strict transform.}
\end{cases}$$
\end{thm}
For each $E_I \subset X$, A'Campo space construction gives the piece $M_{E_I}$ of the Milnor fiber $M$, corresponding to $E_{I}^\circ$. 
For plane curve singularities, we have the following decomposition of the Milnor fiber. $$M=\bigcup_{i\in\cee\cup\css} M_{E_i}\cup\bigcup_{i \neq j \in\cee\cup\css} M_{E_i,E_j}.$$
The key property of the radius zero model is that $\rho^{N_E}$ fixes $M_E$ point-wise.

Our first result is  the following symplectic characterization of rupture divisors.
\begin{thm}\label{thm:A}
Let $f(x,y)$ be an irreducible isolated singularity.
A divisor $E$ is a rupture divisor if and only if $M_E$ contains an embedded $\mathbb{Z}$-graded compact Lagrangian submanifold $L$.
Moreover, such $L$ can be chosen as a geometric vanishing cycle of $f$ and it has a non-vanishing Floer cohomology $HF^*(L,L)$ in $M$.
\end{thm}

We would like to propose a conjecture generalizing the above theorem and its applications.
We note that for an irreducible plane-curve singularity, all poles of topological zeta function are simple; see Example 3.5 and Theorem 4.2 of \cite{Veys}.
\begin{conjecture}\label{conj}[Symplectic Monodromy Conjecture]
Let $f:\mathbb{C}^n \to \C$ have an isolated singularity at the origin. (Hence it is not necessarily irreducible, but reduced.) 
\begin{enumerate}[label=(\Alph*)]
\item If $s_0$ is a simple pole of a $Z_{\text{top},f}$ and $s_0 \neq -1$, then there exists an exceptional divisor $E$ with $s_0=-\frac{\nu_E}{N_E}$ and an embedded $\mathbb{Z}$-graded compact Lagrangian submanifold $L$ contained in $M_E$ with non-vanishing Floer cohomology $HF^*(L,L)$ in $M$.  
\item  A Lagrangian $L$ satisfying $(A)$ can be chosen so that   for $\xi =  exp(2\pi i/N_E)$,
\begin{equation}\label{eq:sum0}
\Phi(L) = \sum_{k=0}^{N_E-1} \xi^{k\nu_E}[\rho^k(L)] \;\; \in H_{n-1}(M;\mathbb{C})
\end{equation} is an eigenvector of  $\rho_*: H_{n-1}(M) \to H_{n-1}(M)$ of  eigenvalue $exp(-2\pi i (\nu_E )/N_E)$.
\item If $0 < \nu_E/N_E<1 $, a Lagrangian $L$ satisfying $(B)$ can be chosen so that $L$ is isotopic to a  Lagrangian $L'$ under the isotopy $M \cong f^{-1}(t) \cap B_\epsilon(0)$ and 
$$\int_{L'} \frac{dx_1 \cdots dx_n}{df} = c t^{\nu_E/N_E -1} + o(t^{\nu_E/N_E -1}), \;\;\; c \neq 0.$$  
This implies that $-\frac{\nu_E}{N_E}$ is a zero of $b_f$ by Malgrange's result \cite{Mal84}.
\end{enumerate}
\end{conjecture}
For non-simple poles, we expect that   relevant Lagrangian submanifolds may not be confined in a single $M_E$. This already happens for plane curve singularities with several irreducible factors, and we will discuss them in the sequel.

If $L$ satisfies the property (A), then  so does $\rho^k(L)$ for $k=1,\cdots,N_E-1$. 
 This is because $\rho$ maps $M_E$ to $M_E$, and maps graded Lagrangians to graded Lagrangians. 
 The condition  $0 < \nu_E/N_E<1 $ in (C) is known to be satisfied for all rupture divisors in reduced plane curve singularities.
 
 The part (A) is the most speculative part of the conjecture, and proposes many interesting problems to symplectic geometry.
 For example,  if $M_E$ with an induced symplectic structure is a subcritical Weinstein manifold, property (A) does not hold since it does not contain such a  Floer non-trivial Lagrangian submanifold. A relation between topological zeta function and Lagrangian submanifold is not clear at all, and is left for future investigation.  The logical basis of Conjecture (A) is that (A) leads to conjecture (B) and (C) in a natural and geometric way, and that the Conjecture (A)--(C) holds for irreducible curve singularities.
 
\begin{thm}
The Conjecture \ref{conj} holds for isolated irreducible plane curve singularities.
\end{thm}
Our proofs of (A) and (B) are geometric and is based mainly on ideas from symplectic geometry and Poincar\'e-Hopf theorem.
Statement (C) follows by applying Loeser's results \cite{Loe} to the constructed Lagrangians.  Theorem \ref{thm:veys} and \ref{thm:A} essentially prove part (A).

The notion of grading will play a central role throughout this paper. The grading in symplectic geometry has been used quite successfully in application to singularity theory. It was already observed by McLean \cite{McLean_2019} that the grading of Floer cohomology of monodromy $\rho^m$, given by Conley-Zehnder index of symplectic fixed points, is related to singularity invariants, such as multiplicity and log canonical thresholds.
We will focus on the concept of $\mathbb{Z}$-graded Lagrangian submanifold which was introduced by Kontsevich \cite{Ko} (and extensively developed by Seidel \cite{Sgr}). If Lagrangians can be equipped with $\mathbb{Z}$-gradings, then their Fukaya category admits an absolute $\mathbb{Z}$-grading. This feature will be essential to show that $\Phi(L)$ is an eigenvector in Conjecture \ref{conj} (B).

Any  grading in this paper is always a $\mathbb{Z}$-grading and we will omit $\mathbb{Z}$ for convenience. Often a non-vanishing complex volume form $\Omega$ on $M$ can be used to define a grading. A Milnor fiber in the tube $f^{-1}(t) \cap B_\epsilon(0)$ admits the holomorphic volume form $\Omega = (dz_1 \wedge \cdots \wedge dz_n)/df$.

Given $\Omega$, the phase function $\theta_L: L \to S^1$ can be defined by choosing an oriented basis $\mathcal{B}$ of  $T_xL$ and considering
the phase $\frac{ \Omega(\mathcal{B})}{| \Omega(\mathcal{B})|}$.
If there exists a continuous lift $\widetilde{\theta}_L: L \to \mathbb{R}$ such that $ \theta_L(x) = exp (\pi i \widetilde{\theta}_L(x))$,
   \[\begin{tikzcd}
	       & \brr \\
	       L & {S^1}
	       \arrow[from=1-2, to=2-2]
	       \arrow["{\exists \widetilde{\theta}_L}", dashed, from=2-1, to=1-2]
	       \arrow["{\theta_L}"', from=2-1, to=2-2]
            \end{tikzcd}\]
$L$ is  said to be \textit{gradable} and a choice $\widetilde{\theta}_L$ is called a \textit{grading} of $L$. 
Monodromy $\rho$ is a graded symplectomorphism, and given a grading of $L$, $\rho(L)$ has an induced grading (See Section \ref{sec:grading} for more details).
 
%If $E$ is an exceptional divisor with numerical data $(N_E,\nu_E)$, $L \subset M_E$ is a graded Lagrangian, and $\rho$ is the monodromy of the radius zero Milnor fiber, then $\rho^N$ fixes $L$ pointwise and the induced grading of $\rho^N(L)$ differs from that of $L$ by $\nu_E-N_E$ (in the convention of \cite{BP}). This is how graded Lagrangians know about the numerical data of resolutions.

Geometric vanishing cycles are also related to the gradability. A simple closed curve $C$ in $M$ is a geometric vanishing cycle 
 if there is a deformation $\tilde{f}$ of $f$ such that $C$ is contracted to a point when transported to a singular fiber of $\tilde{f}$.
Recently, Portilla Cuadrado and Salter \cite{CS} have given a characterization of a geometric vanishing cycle for plane curve singularity
in terms of the vanishing of the winding number of the vector field $\xi_f= (\frac{\partial f}{\partial y}, - \frac{\partial f}{\partial x})$.

We observe that the latter condition is equivalent to the gradability of $C$ as a Lagrangian submanifold (Lemma \ref{lem:wg}).
This lemma can be applied in both directions.  First, we may use the Poincar\'e-Hopf theorem to show that the winding number of $C$ is non-vanishing and then, by the lemma, we have its non-gradability. Secondly, we use the lemma to show that certain graded Lagrangians are geometric vanishing cycles (See section \ref{sec:gr}). 
We prove half of Theorem \ref{thm:A}, at the end of Section 4 using these ideas. Namely, if $E$ is not a rupture divisor, then $M_E$ does not contain a graded Lagrangian submanifold.

Proof of the other half of Theorem \ref{thm:A} is given in Section \ref{sec:grading}$\sim$\ref{sec:rv}. We construct geometric vanishing cycles that lie inside single (rupture) component of the A'Campo decomposition of the Milnor fiber. Namely, we construct an embedded curve with a vanishing winding number of $\xi_f$.  Note also that  a graded Lagrangian $L$ does not bound a holomorphic disk and hence $HF^*(L,L) \neq 0$.

For this purpose,  we first find a homotopy formula relating the winding number of a possibly immersed curve and the Conley-Zehnder indices of symplectic fixed points of monodromy iterates $\rho^m$ (Proposition \ref{prop:wind}). Here the homotopy exists in the mapping torus of $\rho^m$. 

\begin{figure}[h]
    \centering
    \includegraphics[width=0.7\linewidth]{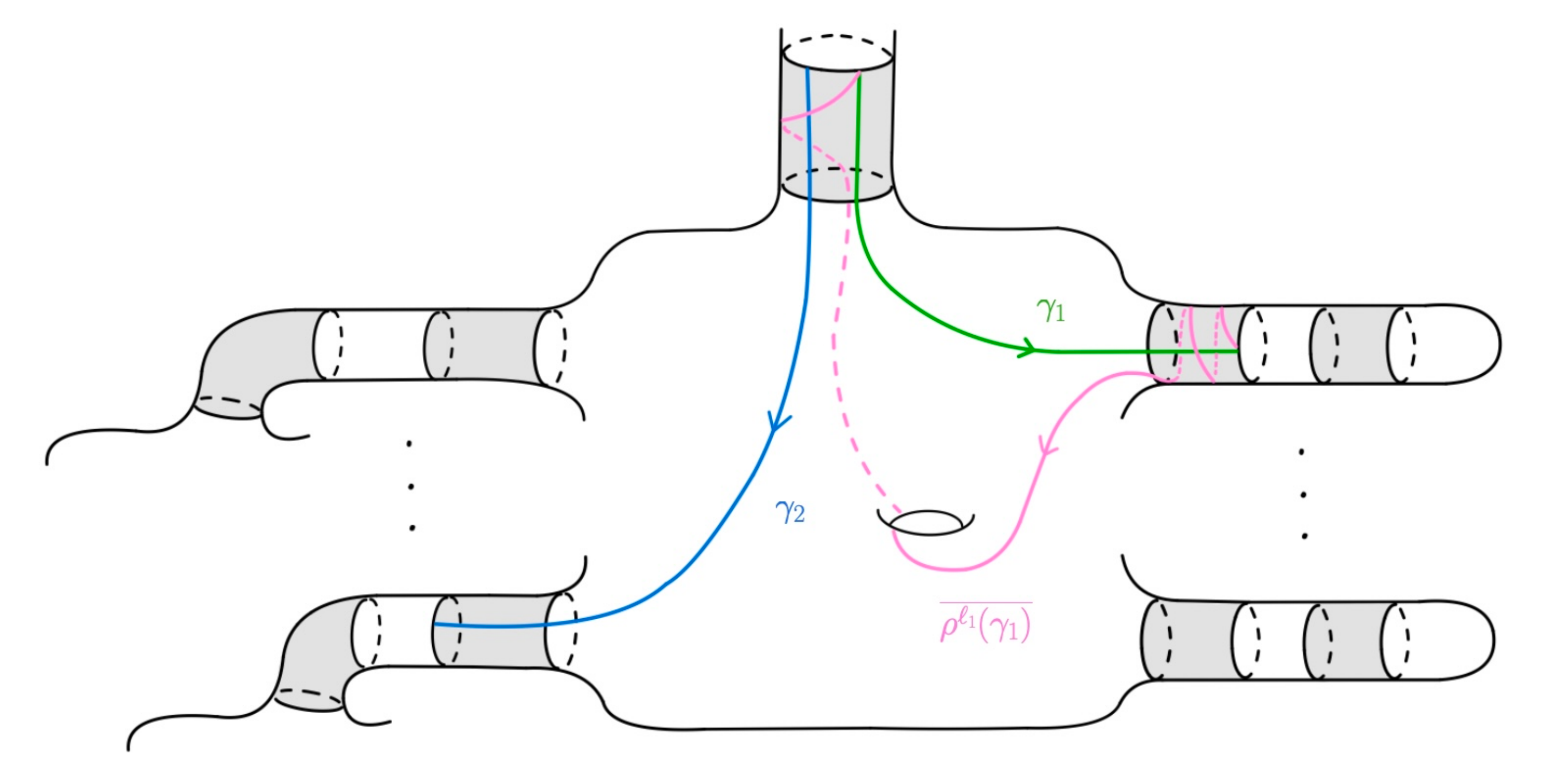}
    \caption{Choosing $C_1$ and $C_2$ at each rupture divisor}
    \label{fig:c1c2}
\end{figure}

 As a main application,  let $(E_1,E_2,E_3)$ be divisors forming $A_3$-Dynkin (sub)graph in the resolution graph of $f$ such that $E_2$ is a rupture divisor (we call them $A_3$-chain for short).
We can choose a path $\gamma_1$ concatenated with (the orientation reversal of) its monodromy image $\rho^{l_1}(\gamma_1)$ (as illustrated in Figure \ref{fig:c1c2}) for $l_1=\lcm(N_1,N_3)$.
This can be smoothed into an immersed curve and its winding number can be explicitly given (Proposition \ref{prop:3div}). By taking a surgery at the immersed points, we can get an embedded curve with an explicit winding number,
which can be placed inside $M_{E_2}$ after an isotopy.

It turns out that the resulting curve generally has  a non-vanishing winding number (Proposition \ref{prop:wnz}).
Its proof is based on the Poincar\'e-Hopf theorem.

To overcome this phenomenon, we choose  two different linear $A_3$-chains in the resolution graph with a rupture divisor in the middle, and obtain two embedded curves $C_1$ and $C_2$ in $M_E$ with non-vanishing winding numbers $w_1$ and $w_2$.  We arrange $C_1$ and $C_2$ so that
they intersect at one point with each other. Now, we can obtain an embedded connected closed curve $L$ with vanishing winding number
by taking the surgery of  copies of $C_1$ and $C_2$. This curve $L$ is therefore a desired geometric vanishing cycle. (See Definition \ref{def:C}).

To make the constructions precise, we need a precise understanding of the monodromy $\rho$. 
This is given by the work of A'Campo and radius zero Milnor fiber of  Fern\'andez de Bobadilla-Pe\l ka. Recall that irreducible plane curve singularities can be expressed in terms of Puiseux pairs $\{(m_i,n_i)\}_{i=1}^s$ which gives the pairs $\{(p_i,q_i)\}_{i=1}^s$ that describes the link of the singularity as iterated torus knots.
In this case, the minimal embedded resolution has $s$ rupture divisors, and their multiplicities can be expressed in terms of the link type.
Also, A'Campo gave a topological description of the monodromy map, by observing that each $M_{R(i)}$ for the $i^{th}$ rupture divisor $E_{R(i)}$ can be identified with
 the copies of  Brieskorn-Pham Milnor fiber $M_{p_i,q_i}$ (with real blowups at fixed points). The symplectic model of Fern\'andez de Bobadilla-Pe\l ka also has this property as well.
 (See section \ref{sec:RA}).

The novelty of our construction lies in how the graded curves are used to determine eigenvectors in Conjecture (B)
using the standard Maslov index formula.
 \begin{thm}\label{thm:B}
 For a rupture divisor $E$, let $L$ be the geometric vanishing cycle  in $M_E$ defined in Definition \ref{def:C}.
 Then $\Phi(L)$ from \eqref{eq:sum0} is a monodromy eigenvector of $\rho_*:H_1(M,\mathbb{C}) \to H_1(M,\mathbb{C})$ of eigenvalue $exp(-2\pi i \nu_E/N_E)$.
 \end{thm}
 From the definition of $\Phi(L)$, we have $\rho_* (\Phi(L)) = exp(-2\pi i \nu_E/N_E) \Phi(L)$, and hence it is enough to show that $\Phi(L)$ is non-zero in homology. 
 In fact, if $exp(-2\pi i \nu_E/N_E)$ is an eigenvalue of $\rho_*$, then $\Phi(L)/N_E$ is a projection of $L$ to the corresponding eigen-space.
 
When $(\nu_E, N_E)$ are not relatively prime, checking whether  $exp(-2\pi i \nu_E/N_E)$ is an eigenvalue of $\rho_*$ is a non-trivial problem.
Suppose that $M_{R(k)}$ consists of copies of  the Milnor fiber $M_{p_k,q_k}$.
We first show that if $p_k \nmid \nu_E$ and $q_k \nmid \nu_E$, then $exp(-2\pi i \nu_E/N_E)$ becomes an eigenvalue, and the projection to the eigenspace is non-zero.

Now if  $q_k$ divides $\nu_E$  then we show that $L, \rho^{m}(L),\cdots, \rho^{mq_k}(L)$ for some $m$ should bound a polygon in $M$ for our particular choice of 
geometric vanishing cycle $L$. On the other hand, the same divisibility implies that gradings of these Lagrangians can be defined via pullbacks from each other. In particular, this implies that the intersection degrees of Lagrangians at vertices of the polygon  are all the same. Now applying the standard Maslov index formula for a polygon will imply the contradiction.

When $p_k$ divide $\nu_E$, the same argument works except that the resulting polygonal region has some genus. But using the Puiseux data, we can still obtain the contradiction.

The key point is how the numerical data, monodromy iterates and curves interact with each other.
The ratio of numerical data $\nu_E/N_E$ is intimately related to the change of symplectic grading under the monodromy, and geometric vanishing cycles are class of curves that
admit $\mathbb{Z}$-grading data. Grading data of a curve and that of  its monodromy iterates can be explicitly related for certain cases, and together, they prohibit the vanishing of $\Phi(L)$ in  homology via Maslov index formula.  This proves the  Conjecture \ref{conj} (B).

For each rupture divisor $E_{R(i)}$, we can find such a geometric vanishing cycle $L_i$ and
in Proposition \ref{prop:bs}, we show that  $\{L_i, \rho(L_i), \cdots, \rho^{N_{R(i)}-1}(L_i) \}_{i=1}^s$ generate $H_1(M,\mathbb{Q})$.
 In particular, its linear combination can span a homology cycle that can be related to the twisting cycles of Loeser \cite{Loe}. This can be used to prove  Conjecture \ref{conj} (C) . 

Lastly, it would be also interesting to test the Conjecture \ref{conj} for  higher dimensional singularities.
It appears to hold for homogeneous polynomials but a full analysis of this case and its generalizations is left for future work.

AI was not used in the main mathematical part of our paper except at the following points: 
ChatGPT 6.0 was used to generate figures from our sketches, to check the almost complete draft which was made without AI and
find minor errors. It streamlined the linear algebra part on Section 8, simplifying the original proof given in the draft.
It was also used to check if there are counter-examples to our conjecture for general singularities, and adjust the conjecture accordingly.

\section{A non-gradability of a Lagrangian submanifold}\label{sec:gr}
In this section, we show that the  gradability of a simple closed curve as a Lagrangian submanifold, can be determined from a winding number of a vector field dual to $\Omega$.

\subsection{Vector field and geometric vanishing cycles}
Given an isolated plane curve singularity $f:\mathbb{C}^2 \to \mathbb{C}$,  Portilla Cuadrado and Salter  \cite{CS} considered the following 
non-vanishing vector field $\xi_f$ on the Milnor fiber in the tube $M_t=f^{-1}(t) \cap B_\epsilon$ defined by
$$\xi_f =  (\frac{\partial f}{\partial y}, - \frac{\partial f}{\partial x}).$$
Namely, one can check that $\xi_f$ is tangent to $M_t$ and  vanishes only at the origin.
$\xi_f$ is the Hamiltonian vector field for the complex symplectic form $dx \wedge dy$ on $\mathbb{C}^2$.

\begin{definition}[Winding number]\label{defn:windingnumber}
Let $\gamma:\mathbb{R}/\mathbb{Z} \to M_t$ be a regular parametrization of an oriented embedded loop $C$ on the Riemann surface $M_t$. Identifying each tangent space $T_{\gamma(s)}$ with $\mathbb{C}$, we can choose a continuous map $\theta: [0,1] \to \mathbb{R}$ such that
$\xi_f (\gamma(s))$ is in the same direction as $e^{\pi i \theta(s)}\gamma'(s)$.
The difference $(\theta(1) - \theta(0))/2$ is an integer, called the {\em winding number} of $\xi_f$ on $C$.   
 \end{definition}

Using $\xi_f$ as a framing of $M_t$ and studying the framed mapping class group of $M_t$, they proved the following remarkable theorem. 
\begin{thm}[Portilla Cuadrado, Salter\cite{CS}]\label{thm:PS}
If $M_t$ has genus $\geq 5$, and not of $A_n$ or $D_n$ type,  then a non-separating simple closed $C$ is a geometric vanishing
cycle if and only if winding number of $\xi_f$ along $C$ is equal to zero.
\end{thm}
By Corollary 4.11 \cite{CS}, the vanishing of the winding number for geometric vanishing cycles holds in general without assumptions.

On the other hand, from  the standard Poincaré-Hopf theorem for a surface, we can prove:
\begin{lemma}\label{cor:PH}
Let $M$ be a Riemann surface with boundary components $\partial_1M,\cdots \partial_k M$ with the induced boundary orientations.  Let $V$ be a non-vanishing vector field $V$  on $M$.
Denote by $w_i$ the winding number of $V$ relative to $\partial_i M$.
Then, we have 
$$\sum_{i=1}^k w_i = - \chi(M).$$ 
\end{lemma}
\begin{proof}
Cap off each boundary $\partial_i M$ with a disk $D_i$ to obtain a closed Riemann surface $\widehat{M}$ and extend $V$ to $\widetilde{V}$ on $\widehat{M}$ so that it is also non-vanishing possibly except at the origin of $D_i$. Such an extension can be chosen so that if $V$ on $\partial_i M$ has the winding number $w_i$, then $\widetilde{V}$ at the origin of $D_i$ has an isolated zero with index $\iota_{\widetilde{V}}(0) = 1- w_i$.
Now,  Poincaré-Hopf theorem for $\widehat{M}$ implies that
$$\sum_{x \in \widehat{M}, \widetilde{V}(x)=0} \iota_{\widetilde{V}}(x)  = \sum_i (1-w_i) =  \chi(\widehat{M}).$$
Then, $\chi(\widehat{M}) - \textrm{(number of boundary components)} = \chi(M)$ proves the lemma.
\end{proof}

\subsection{Graded Lagrangians}
We first observe the duality between the holomorphic volume form $\Omega$ and $\xi_f$ on $M_t$. Let
$$\Omega: =\frac{dx \wedge dy}{df}$$  be the holomorphic volume form on $M_t$.  
\begin{lemma}
$- \xi_f$ is the dual vector field of $\Omega$. Namely, $\Omega (-\xi_f) = 1$.
\end{lemma}
\begin{proof}
In the open set $\{ \frac{\partial f}{\partial y} \neq 0\}$, $\Omega = - (\frac{\partial f}{\partial y})^{-1} \cdot dx$.
\end{proof}
This point of view will enable us to relate the gradings in symplectic geometry and  winding numbers.

Given a holomorphic volume form $\Omega$ as above, graded Lagrangian submanifold $L \subset M$ with respect to $\Omega$ can be defined
as in the introduction. Not every Lagrangian admits a grading. For example, the unit circle $S^1 \subset \mathbb{C}^*$ is not gradable with  a volume form $dz$ but is gradable with a volume form $dz/z$.

The duality of $\Omega$ and $-\xi_f$ implies the following.
\begin{lemma}\label{lem:wg}
An oriented embedded loop  $C$ in the Milnor fiber $M_t$  is gradable as a Lagrangian with respect to the holomorphic volume form $\Omega$ if and only if the winding number of $\xi_f$ along $C$ vanishes.
\end{lemma}
\begin{proof}
To define $\theta(t)$, $\xi_f$ is measured against  the tangent vector $\gamma'(t)$, but for $\theta_C(x)$, $\gamma'(t)$ is measured against $\Omega$. We can choose a continuous lift $\widetilde{\theta_C}$ on $\gamma\mid_{(0,1)}$ so that 
\begin{equation}
exp(2\pi i \theta(t)) = exp (-\pi i \widetilde{\theta_C}).
\end{equation}
Hence winding number vanishes if and only if $\widetilde{\theta_C}$ extends continuously at $\gamma(0)=\gamma(1)$.
\end{proof}

Given two graded Lagrangians $L$ and $L'$, the degree $|p|$ of an intersection $p \in L \cap L'$
as a generator of Floer complex $CF^\bullet(L, L')$ is  determined by the grading data $\theta_L(p) \in \mathbb{R}$ and
$\theta_{L'}(p) \in \mathbb{R}$. Namely, $|p|$ is the least integer greater than or equal to the difference:
$$ |p| = \lceil \widetilde{\theta}_{L'} (p) - \widetilde{\theta}_L(p) \rceil \in \mathbb{Z}.$$
When Lagrangians are curves, $|p|$ may be understood as the winding number of a loop of Lagrangian subspaces in the following way. First, rotate the line $T_pL \subset T_pM$ until it becomes $T_pL'$ as a graded Lagrangian subspace, and add an additional counter-clockwise rotation to return to $T_pL$ to form a loop. The last step corresponds to the ceiling operation.

The same intersection $p \in L' \cap L$  when regarded as a generator of $CF^\bullet(L', L)$,
is denoted by $\overline{p}$. It is known that $|\overline{p}| =\dim L - |p|$.

The Fukaya category of graded Lagrangians admits an absolute $\mathbb{Z}$-grading
(whereas the ungraded oriented Lagrangians admit only $\mathbb{Z}/2\mathbb{Z}$-grading).
Namely, consider a family of distinct graded Lagrangian submanifolds in a symplectic manifold
(that intersect transversely to each other).
For $(k+1)$ Lagrangians $L_0,\dots,L_k$ in this family, the rigid count of $J$-holomorphic polygons with boundary conditions defines an $A_\infty$-operations of degree $2-k$: 
$$m_k: CF^\bullet(L_0,L_1) \otimes \cdots CF^\bullet(L_{k-1},L_k) \to CF^\bullet(L_0,L_k).$$ 

\begin{figure}[h]
    \centering
    \includegraphics[width=0.8\linewidth]{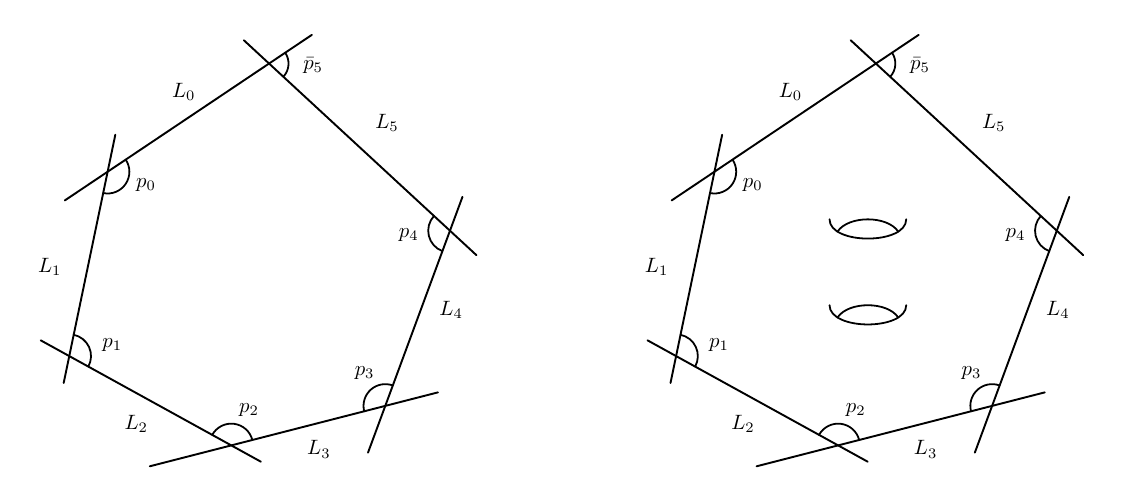}
    \caption{Index computations for a polygon and its higher genus analogue}
    \label{fig:regions}
\end{figure}

When the symplectic manifold is a surface $M$ and
Lagrangian submanifolds $L_0,\cdots, L_k$ are
distinct compact embedded curves, and  suppose there are intersection points $p_i \in L_i \cap L_{i+1}$ (with $L_{k+1}=L_0$) such that the curves bound an (immersed) a $(k+1)$-gon with convex corners, whose vertices are $p_0,\cdots,p_k$ in a cyclic order (see Figure \ref{fig:regions} left).

Then, this polygon contributes an output $\overline{p_k}$ to an $A_\infty$-operation  $m_k(p_0,\cdots,p_{k-1})$ and we have 
 \begin{equation}\label{eq:index}
 |\overline{p_k}|  = |p_0| + \cdots +|p_{k-1}|   + 2- k. 
 \end{equation}
If Lagrangians are graded (resp. oriented but ungraded), this is an identity in $\mathbb{Z}$ (resp. $\mathbb{Z}/2\mathbb{Z}$).

When the polygon is replaced by the surface $S$ (obtained by a connected sum  of genus $g$ surface and the polygon),
degree formula is modified as follows (see Figure \ref{fig:regions} for $g=2$ case).
\begin{equation}\label{eq:indexg}
|\overline{p_k}|  = |p_0| + \cdots +|p_{k-1}|   + 2-k -4g 
\end{equation}

One way to check these formulas is as follows.

The intersection degree is invariant under a continuous deformation of a given vector field. Given any vector field on a polygon, we place the polygon on a plane and deform the vector field
to be a  constant one on this plane. In this case, this identity follows from $ |p_0| + \cdots + |p_k| = k-1$ for a $(k+1)$-gon,  where $\pi (k-1)$ is the sum of  interior angles of the $(k+1)-$gon on a plane.

Given a genus $g$ surface $\Sigma$ with one boundary component, the winding number at the boundary is nothing but $- \chi(\Sigma) = - 1 +2g$ (see Lemma \ref{cor:PH}). (For $D^2 \subset \mathbb{C}$, constant vector field on $\partial D^2$ has a winding
number $-1$).

Now, to prove \eqref{eq:indexg}, we may assume that neighbhorhood of $\partial S$ lies on a plane, and we continuously deform the  vector field on $S$ of genus $g$ so that it is a constant vector field near $\partial S$ except on a small neighborhood of a point on the edge $L_0 \cap S$ where it rotates $2g$ times.
This implies that  $|p_0| + \cdots + |p_k| = k-1 +2 \cdot 2g$: The additional winding of the reference vector field (compared to the constant one) affects negatively the resulting total winding of the grading function $\widetilde{\theta}_{L_0}$, and hence positively
on the intersection degree $|p_1|$. And the additional factor $2$ is needed to relate winding numbers to Maslov indices.

\section{Puiseux pairs and topology of the Milnor fiber}
Let $f\in\bcc\{x,y\}$ be an irreducible and has isolated singularity at the origin.
By Puiseux expansion theorem and removing the non-characteristic terms, we obtain the Puiseux expansion of $f$:
\begin{equation}\label{eq:puiseux}
y = x^\frac{m_1}{n_1}+x^\frac{m_2}{n_1n_2}+\cdots+x^\frac{m_s}{n_1\cdots n_s},
\end{equation} 
 where $(m_1,n_1),\dots, (m_s,n_s)$ are the pairs of positive integers satisfying
 \begin{itemize}
 \item $\gcd(m_j,n_j)=1$ and $n_j \geq 2$ for all $j$
 \item  $m_1 > n_1$ and  exponents get bigger in \eqref{eq:puiseux}. Namely, $m_j > m_{j-1}n_j$ for $j \geq 2$.
\end{itemize}
We call $(m_1,n_1),\dots, (m_s,n_s)$ the \textit{Puiseux pairs} of $f$.  Multiplicity $m$ of $f$ satisfies $m=n_1\cdots n_s$.
 
It is known that the Puiseux pairs determine the topological type of singularity and also the minimal embedded resolution graph.
Hence those of $f$ and \eqref{eq:puiseux} are the same.   We refer readers to Wall \cite{Wall} Proposition 4.3.8 for more details.

The link of the singularity $f$ is an iterated torus knot, in particular, starting from an unknot $\mathcal{L}_0$,
we may take inductively $r$-th knot $\mathcal{L}_r$ to be the $(p_r,q_r)$-satellite knot of $\mathcal{L}_{r-1}$.
Here $(p_r,q_r)$ is defined by the following formula ( \cite{Brau} or see \cite{Le03} Theorem 2.3.2).
\begin{definition}\label{defn:pq}
We define $\{(p_i,q_i)\}_{i=1}^s$ from $\{(m_i,n_i)\}_{i=1}^s$ as follows.
\begin{align*}
    &p_1 = m_1\\
    &p_i = m_i-m_{i-1}n_i + p_{i-1}n_{i-1}n_i\quad\text{for }i>1 \\
    &q_i =n_i\quad\text{for }i\geq 1.
\end{align*}
We will call $\{(p_i,q_i)\}_{i=1}^s$ the link type of $f$.

We define $I_s =1$, and for $ 1 \leq i < s$, we define
$$I_i = q_{i+1}\cdots q_{s}.$$
\end{definition}
\begin{example} 
    \label{ex: Puiseux length 3}
    Let $f\in\bcc\{x,y\}$ be a singularity whose Puiseux expansion is 
    \begin{align*}
        y &= x^\frac{45}{30}+x^\frac{50}{30}+x^\frac{52}{30}\\
        &=x^\frac{3}{2}+x^\frac{10}{2\cdot3}+x^\frac{52}{2\cdot 3\cdot 5}.
    \end{align*}
    Then, its Puiseux pairs are $(3,2),\,(10,3),(52,5)$ and its link type is  $(3,2),(19,3),(287,5)$.
\end{example}

A'Campo \cite{AC1} gave a topological description of the Milnor fiber $M$ of link type $\{(p_i,q_i)\}_{i=1}^s$.
Roughly $M$ consists of Brieskorn-Pham Milnor fibers (with some holes),  which are connected by cylinders.

 Before going into detail, recall that the  Milnor fiber $M_{p,q}$ of the Brieskorn-Pham polynomial $F_{p,q}=x^p+y^q$ may be taken as 
$$\{(x,y) \in B_R(0) \subset \mathbb{C}^2 \mid x^p+y^q=1\}$$
for some large $R$. Note that $M_{p,q}$ admits $\Z/pq\Z$-action, given by $(x,y) \to (\xi^q x, \xi^p y)$ for $\xi = e^{2\pi i/pq}$.
This equals the monodromy map of $F_{p,q}$ (which moves the boundary) as $F_{p,q}$ is weighted homogeneous.
Here, the orbit of $(1,0)\in M_{p,q}$ consists of $p$ points with stabilizer $\Z/q\Z$, and the orbit of 
$(0,1)$ consists of $q$ points with stabilizer $\Z/p\Z$.  

For $f$ of link type $\{(p_i,q_i)\}_{i=1}^s$, its (topological) Milnor fiber $M$ can be
constructed inductively as follows.
First, let $M_{(1)}=M_{p_1,q_1}$ be the Milnor fiber of Brieskorn-Pham polynomial $F_{p_1,q_1}$.
Then, $M_{(r)}$ is obtained from the Milnor fiber of  $F_{p_r,q_r}$ by the following operation.
At the orbit of $(0,1)$ in $M_{p_r,q_r}$,  we take the real oriented blowups and obtain $q_r$ boundary circles.
We attach $q_r$ copies of $M_{(r-1)}$ to these circles using cylinders and obtain the $r$-th step surface $M_{(r)}$.
The Milnor fiber $M$ of $f$  is  homeomorphic to $M_{(s)}$.

\begin{figure}
    \centering
    \includegraphics[width=0.8\linewidth]{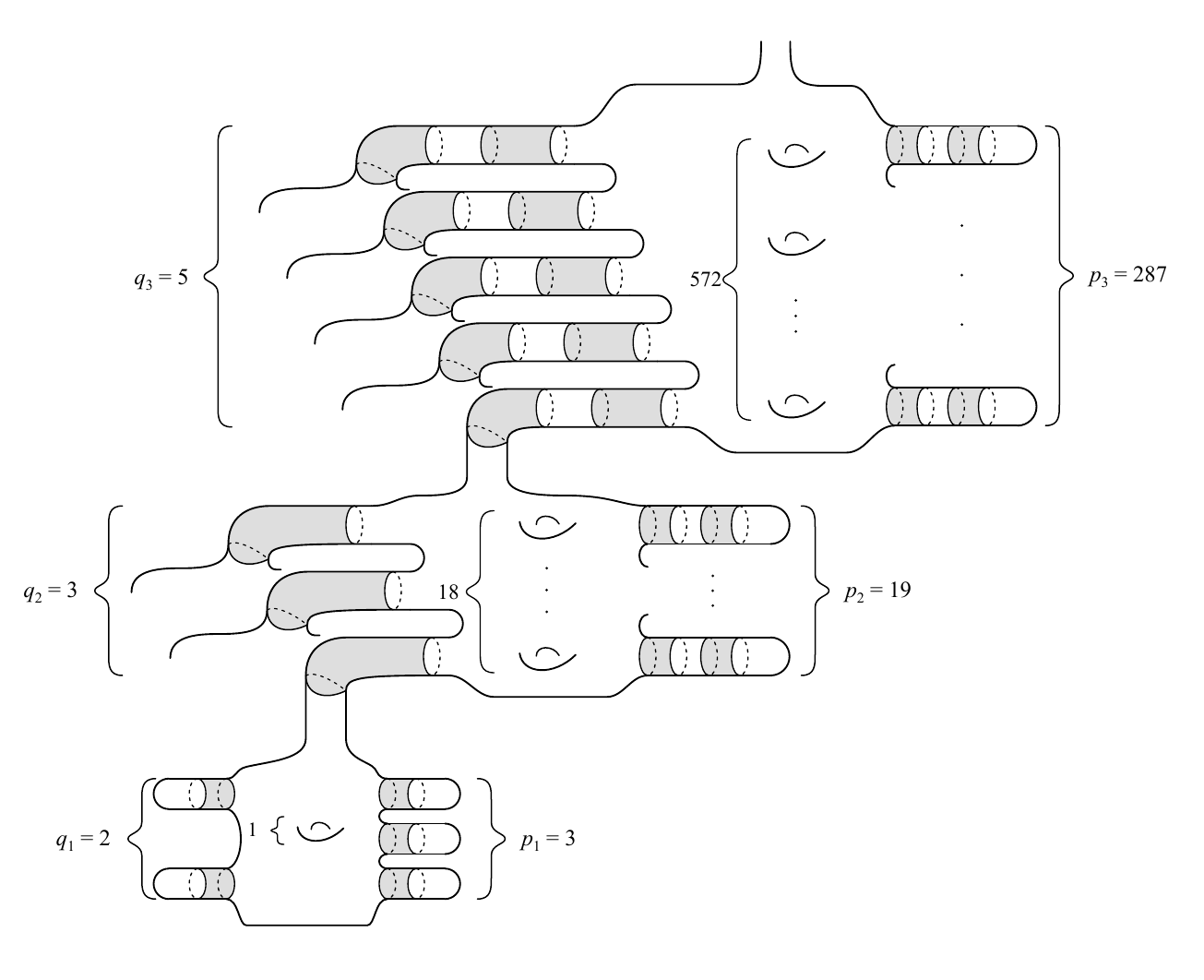}
    \caption{Milnor fiber of Example \ref{ex: Puiseux length 3}}
    \label{fig:Milnor fiber of ex}
\end{figure}

One may draw the Milnor fiber $M = M_{(s)}$ so that each $F_{p_r,q_r}$ component is on the $r$-th floor.
For any $r$, $r$-th floor contains $I_{r}$-copies of $M_{p_r,q_r}$.
The case of Example \ref{ex: Puiseux length 3} is illustrated in Figure \ref{fig:Milnor fiber of ex}. 
The same structure exists in the A'Campo space of the minimal embedded resolutions of $f$, and
this will be discussed in the next section.

A'Campo also gave a description of the topological monodromy $\rho$ of $f$.
For $s=1$, $f$ is a Brieskorn-Pham polynomial and its monodromy is the weight action described above.
For $s>1$, monodromy shifts $I_r$-copies $M_{p_r,q_r}$ around, hence preserving each floors.
To describe the monodromy more precisely, recall that $r$-th inductive Milnor fiber $M_{(r)}$ consists of
one Brieskorn-Pham piece $M_{p_r,q_r}$ and $q_r$-copies of $M_{(r-1)}$ connected by cylinders.
We label $M_{(r-1)}^{(k)}$ to be $k$-th copy for $k=1,\cdots,q_r$. By choosing
an appropriate identification of local pieces with the standard Brieskorn-Pham Milnor fibers, and choosing the indices of copies carefully,
A'Campo  described the topological monodromy $\rho=\rho_s$ of $M_{(s)}$  inductively as follows.

For $ 1 < r \leq s$, define the mondromy $\rho_{r}$ on $M_{r}$
assuming that $\rho_{r-1}:M_{(r-1)} \to M_{(r-1)}$ is already defined.
\begin{enumerate}
    \item $\rho_{r}$ on $M_{p_r,q_r}$ is the standard weight action of Brieskorn-Pham Milnor fiber.
    \item $\rho_{r}$ sends  $(k)$-th piece $M_{(r-1)}^{(k)}$ to $(k+1)$-th piece $M_{(r-1)}^{(k+1)}$ by the identity map for $1\leq k \leq q_r-1$.
    \item $\rho_{r}$  sends the last piece $M_{(r-1)}^{(q_r)}$ to the first piece $M_{(r-1)}^{(1)}$ by the monodromy $\rho_{r-1}$.
\end{enumerate} 
And there are  corresponding shifts and non-trivial twists in the connecting cylinders as well.

Lastly, as observed in \cite{AC1}, the homology of the Milnor fiber $H_1(M;\mathbb{Z})$ satisfies the following identity.
Note that the central circles of the connecting cylinders are homologically trivial (as they bound a surface from the lower floors). Moreover, we have $coker(H_1(\partial M_{(i-1)})\rightarrow H_1(M_{(i)}\setminus M_{(i-1)}))\simeq H_1(M_{p_i,q_i}).$ 
Hence Mayer-Vietoris theorem gives an isomorphism
\begin{equation}\label{eq:H1}
H_1(M)\simeq \oplus_{i=1}^s H_1(M_{p_i,q_i})^{I_i}.
\end{equation}
%Here any generator in $H_1(M_{p_i,q_i})$ can be chosen to avoid $\Z/p\Z,\Z/q\Z$ fixed points, and hence lies in $M_{R(i)}$, and gives a corresponding class in $H_1(M)$.

\begin{figure}
    \centering
    \includegraphics[width=0.8\linewidth]{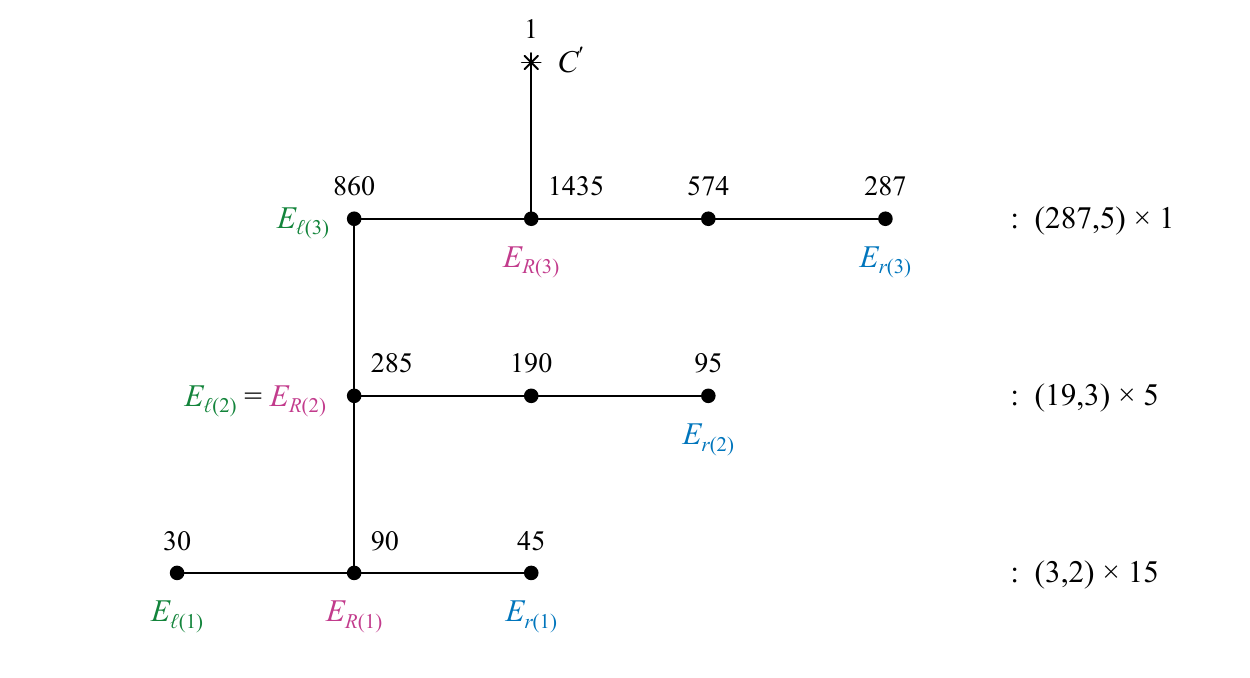}
    \caption{Resolution graph of Example \ref{ex: Puiseux length 3}}
    \label{fig:resol. graph of ex}
\end{figure}

\section{Resolution graph and A'Campo space}\label{sec:RA}
In this section, we briefly recall the resolution graph and its relation to the topology of the Milnor fiber.

For $f$ with Puiseux pairs $\{(m_i,n_i)\}_{i=1}^s$, there is a method using the Euclidean algorithm to obtain the minimal  embedded  resolution.
We refer the reader to \cite[Chapter 8]{brieskorn2012plane} for more details. See Figure \ref {fig:resol. graph of ex} for the resolution graph of Example \ref{ex: Puiseux length 3}.  Given the Puiseux pairs $\{(m_i,n_i)\}_{i=1}^s$, associated resolution graph looks like a mobile consisting of $s$ floors of exceptional divisors. As in  Figure \ref {fig:resol. graph of ex},  the strict transform $C'$ is at the top ($s+1$)-th floor and the mobile is hang from there, connected to the $s$-th floor.  Note that there is only one rupture divisor in each floor, hence a total of $s$ rupture divisors .

\begin{remark}
We will not need the $m$-separating condition which is often required to simplify the fixed point loci of $m$-th iterates of the monodromy.  Such a condition requires additional blow-ups from the minimal resolution. The construction in our paper can be also adapted to such resolutions analogously.
\end{remark}

We set the notations of $E_{l(r)},\, E_{r(r)}$ and $E_{R(r)}$ for the left-end, the right-end and the rupture divisor at $r$-th floor (which is a linear chain
of divisors).
Our convention of the resolution graph is that the rupture divisor $E_{R(r)}$ is connected to $E_{R(r+1)}$ via  $E_{l(r+1)}$ and not via  $E_{r(r+1)}$.
And if $r=1$, we suppose that $E_{l(1)}$ appears earlier than  $E_{r(1)}$ in the blowing-up process.
We remark that  sometimes $E_{l(r)}$ and $E_{R(r)}$ may be the same divisor as in the 2nd floor of Figure \ref {fig:resol. graph of ex}.
Note that $E_{l(1)}, E_{r(1)},\dots, E_{r(s)}$ are all the leaves.

The resolution graph determines the topology of the Milnor fiber. In fact, it gives a rather precise description of the
corresponding radius zero A'Campo Milnor fiber.
First, the floor structure of the resolution graph exactly matches that of the topological Milnor fiber in the previous section. Furthermore, we have the following results from \cite[Section 4.2]{de2023arc}.   
\begin{enumerate}[label=(\arabic*)]
    \item Given two intersecting divisors $E$ and $F$, $M_E$ and $M_F$ are connected by $M_{E,F}$, which is the disjoint union of $\gcd(N_E,N_F)$ cylinders. 
    \item If $E$ is a leaf, $M_E$ consists of $N_E$ disjoint disks.
    \item If $E$ is a trunk, $M_E$ is a disjoint union of cylinders, with the number of which being the $\gcd$ of $N_E$ and the multiplicity of either of two divisors adjacent to $E$ (either one gives the same number). %So, in a subgraph consisting solely of trunks, where the endpoints are either a rupture or a leaf, the $\gcd$ of the multiplicities of any two adjacent divisors is all same.
        \item If $E,F$ are any two trunks between $E_{R(i-1)}$ and $E_{R(i)}$, the number of components of $M_E,M_F$ are the same. 
        \item If $E$ is a trunk between the rupture divisor $E_{R(i)}$ and the leaf $E_{r(i)}$ at $i$-th floor, (for $i=1$, we consider both leaf divisors $E_{r(1)}$ and $E_{l(1)}$), the number of components of $M_E$ is $N_{r(i)}$ (for $i=1$ and $E$ is between $E_{R(1)}$ and $E_{l(1)}$, this number is $N_{l(1)}$).
    \item If $E$ is a rupture, $M_E$ consists of $d_E:=\gcd(\{N_F|F\cap E\neq \emptyset\})$ surfaces. Here $\gcd(\{N_F|F\cap E\neq \emptyset\})$ remains invariant even if we omit one of the divisor $F \neq E$ from the set.  Each surface has a genus given by  $1+\frac{1}{2d_E}(N_E-\sum\limits_{\substack{F\cap E\neq \emptyset \\ F\neq E}}\gcd(N_E,N_F))$.

\end{enumerate}

Now, let us check that this matches with the topological Milnor fiber of A'Campo in the previous section.
For this, we need to check the relations between multiplicities of divisors and the link type $\{(p_i,q_i)\}_{i=1}^s$ of $f$.
The following lemma can be easily deduced from the computations in  \cite{oka2010introduction}.
\begin{lemma}
\label{lemma:adjacent multiplicity}
   We have the following. 
    \begin{enumerate}[label=(\arabic*)]
        \item $N_{R(i)}=p_iq_iI_i$ and $N_{r(i)}=p_iI_i$ for $1\leq i\leq s$.
        \item $N_{l(1)}=q_1I_1$
        \item $\gcd(N_{l(i)},N_{R(i-1)})=I_{i-1}$ for $1<i\leq s$. 
    \end{enumerate}
\end{lemma}
\begin{proof}
From Definition \ref{defn:pq}, (1) and (2) is exactly the ones in \cite[5.4]{oka2010introduction}. And (3) is directly from the fact that $E_{l(i)}$ corresponds to the vector $(v,1)$ for some $v\in\bzz_{>0}$ in the toric modification and so its multiplicity $N_{l(i)}$ is $(v,1)\cdot(N_{R(i-1)}, q_{i}I_i)=vN_{R(i-1)}+q_iI_i$. Thus, we see that $\gcd(N_{l(i)},N_{R(i-1)})=\gcd(q_iI_i,N_{R(i-1)})=\gcd(I_{i-1},p_{i-1}q_{i-1}I_{i-1})=I_{i-1}.$ For more details, refer to \cite[Theorem 22 and 5.4]{oka2010introduction}.
\end{proof}

Let us unravel this lemma to check the relation with the previous section. 

At the $i$-th floor for $1\leq i\leq s$, by the above two lemmas, $M_{R(i)}$ consists of
$$ \gcd(I_{i}, q_iI_i, p_iI_i, p_iq_iI_i) = I_i$$ connected components, which equals the number of copies of $M_{p_i,q_i}$
in $M$ in the previous section.
Here $I_{i}$ is the $\gcd$ of multiplicities between  $E_{R(i)}$ the divisor above it from Lemma \ref{lemma:adjacent multiplicity}(3).
And $q_iI_i$ is the $\gcd$ of multiplicities between $E_{R(i)}$ and the divisor immediately to its left (Note that $q_iI_i=I_{i-1}$.)
Next, $p_iI_i$ is the $\gcd$ of multiplicities between $E_{R(i)}$ and its immediate right divisor.
Finally, $p_iq_iI_i$ is the multiplicity of the rupture divisor $E_{R(i)}$ itself. We can also check that each component of $M_{R(i)}$ has genus $\frac{(p_i-1)(q_i-1)}{2}$, which equals that of $M_{p_i,q_i}$. Note that trunk divisors in the resolution give additional cylindrical regions in the Milnor fiber ( See  Figure \ref{fig:Milnor fiber of ex}). Each component of $M_{R(i)}$ has $p_i+q_i+1$ boundaries, where the $q_i$ boundary circles are connected to the components of the left or lower floor via cylinders, $p_i$ boundary circles are connected to the $p_i$-disks via cylinders, and one boundary component is connected to the upper floor component or the strict transform.

Let us check that a component of $M_{R(i)}$ with the induced monodromy action on it can be identified with Milnor fiber $M_{p_i,q_i}$ with real blow-ups at $\Z/p_i\Z$ and $\Z/q_i\Z$ fixed points with the standard monodromy action.  Here, by the monodromy action on $M_{R(i)}$, we mean the $\rho^{kI_i}$-action for $k\in \Z$ so that it comes back to the same component.

Recall from Lemma 3.2.3 \cite{Loemotivic} that for each exceptional divisor $E$ (or strict transform $C'$), there exist a degree $N_E$ branch covering
$\widetilde{E} \to E$, whose branch loci are supported over the intersection points with other divisors.
Here we follow \cite[Section 4.2]{de2023arc} for more explicit explanation and computations for the case of plane curve singularities.  Now, $M_E$ is obtained by the real oriented blow-up of $\widetilde{E}$ at the preimages of branch points, or alternatively $N_E$-fold regular covering of $E^\circ = E \setminus \cup_{F \neq E} F$. 

Note that  for a rupture divisor $E=E_{R(i)}$, $E^\circ$ is a pair of pants with fundamental group
$$\pi_1(E^\circ) = \langle \gamma_a,\gamma_b,\gamma_c \mid  \gamma_a \gamma_b \gamma_c =1 \rangle$$
From the local description of branch points, $M_E$ as a regular covering of $E^\circ$, corresponds 
to the following group homomorphism $h:\pi_1(E^\circ) \to \mathbb{Z}/p_iq_i\mathbb{Z}$.
If $\gamma_a$ is the loop for the upper boundary (toward the strict transform), then $h(\gamma_a)$ is a generator of $\Z/p_iq_i\Z$, so we may
set it to be $-1$.
If $\gamma_b$ is the loop for the right boundary  (toward the disks), then $h(\gamma_b)$ should have
order $q_i$. If $\gamma_c$ is the loop for the lower boundary,  then $h(\gamma_c)$ should have
order $p_i$. Using Chinese remainder theorem and the relation $h(\gamma_a)+h(\gamma_b) +h(\gamma_c)=0$, one can show that such a homomorphism $h$ is unique
and agree with the one coming from the Milnor fiber of the Brieskorn-Pham polynomial. This allows us to use the combinatorial model of Brieskorn-Pham Milnor fiber for $M_E$.

Now, we can give a proof of half of the Theorem \ref{thm:A} that
if $E$ is trunk or leaf divisor, $M_E$ does not support any graded Lagrangian submanifold.
\begin{proof}[Proof of Theorem \ref{thm:A} (1)]
It is enough to show that any embedded closed curve therein  has a non-vanishing winding number of $\xi_f$.
 If $E$ is a leaf divisor, $M_E$ is a union of disks.
Any embedded closed curve in one of the disks bounds a disk, and hence the winding number equals $(-1)$ (see Lemma \ref{cor:PH}). Thus, such a curve is not gradable.

If $E$ is a trunk divisor, $M_E$ is a union of cylinders. We claim that the middle circle $S^1$ in any of these cylinders have non-vanishing winding number of $\xi_f$. This $S^1$ bounds
a Riemann surface $\Sigma$ (clear from the above description of the Milnor fiber). Hence its winding number is $-\chi(\Sigma) = 2g(\Sigma)-1 \neq 0$ by Lemma \ref{cor:PH}.
\end{proof}

\section{Homotopy formula relating winding numbers and CZ indices}\label{sec:grading}
We introduce a  homotopy method which enables us to compute the winding numbers of $\xi_f$ along a curve from Conley-Zehnder indices of
fixed points of $\rho^m$.

For an exact graded symplectomorphism $\phi:M \to M$, each fixed point $x \in M$ of $\phi$ defines a loop $l_x$ 
in the mapping torus $T_\phi$ (i.e. $T_\phi=M \times [0,1] / (p,1) \sim (\phi(p),0)$).  And Conley-Zehnder index measures the winding number of the symplectic parallel transport of $T_\phi \to \mathbb{R}/\mathbb{Z}$ given by $(-,t)\mapsto t$ along this loop (with respect to a trivialization coming from the choice of a grading).

Let us first describe the homotopy that we will use. 
Given a smooth path $\gamma$ connecting two fixed points, say $\gamma(0)= x, \gamma(1)=y$ in the Milnor fiber $M$,
$\phi(\gamma)$ is a path in $M$ with the same end points as $\gamma$. Then, a key observation is the following homotopy.
\begin{lemma}\label{lem:homotopy}
A loop  $l_x$ is homotopic to $\gamma \ast l_y \ast \overline{\phi(\gamma)}$ in the mapping torus $T_\phi$.
\end{lemma}
\begin{proof}
Homotopy $H(s,t)$ is easy to construct. For each $0 \leq s \leq 1$, $H_s(t)=H(s,t)$ is the concatenation of  three paths, first $\gamma\mid_{[0,s]}$, next the path $l_{\gamma(s)}$ given by the symplectic parallel transport around the mapping torus
from $\gamma(s)$ to $\phi(\gamma(s))$, and finally the path $\overline{\phi(\gamma)}$ from $\phi(\gamma(s))$ to $\phi(\gamma(0))$ traveling
backward.
\end{proof}

We will use this homotopy to compute the winding number of $\xi_f$  on the smoothing of the loop $\gamma \ast  \overline{\phi(\gamma)}$,
from the Conley-Zehnder indices of $x$ and $y$.

Let us describe the simplest setting that this can be applied.
Let $E,F$ be two exceptional divisors with $E\cap F\neq \emptyset$. The connecting region $M_{E,F}$ consists of $\gcd(N_E,N_F)$ copies of cylinders.
\begin{definition}\label{defn:cylp}
Choose a parametrization of each cylinder $K$ of  $M_{E,F}$  as $$(t,\theta)\colon K\rightarrow [0,1]\times \mathbb{R}/\mathbb{Z}$$ such that
$t^{-1}(0)=K\cap E$ and $t^{-1}(1)=K\cap F$, and the complex structure on $K$ equals to that of $[0,1] \times \mathbb{R} \subset \mathbb{C}$.
Here we also fix an identification $\mathbb{R}/\mathbb{Z} \stackrel{exp(2\pi i \cdot)}{\longrightarrow} S^1 \subset \mathbb{C}$ and the counter-clockwise orientation on $S^1$. The middle circle $\{\frac{1}{2}\} \times S^1$  in  each cylinder $K$ of  $M_{E,F}$ will be  denoted by $S^1_{E,F}$.
\end{definition}

The following lemma is based on the idea of A'Campo  \cite{AC1} that monodromy on an interpolation region is given by a specific rotation. 
This can be realized very explicitly on the radius zero Milnor fiber model of $f$, developed by \cite{BP} (see  \cite[Remark 4.6]{de2023arc} or Lemma \ref{lemma:lcm lemma in arc conj.})

\begin{figure}
    \centering
    \includegraphics[width=0.5\linewidth]{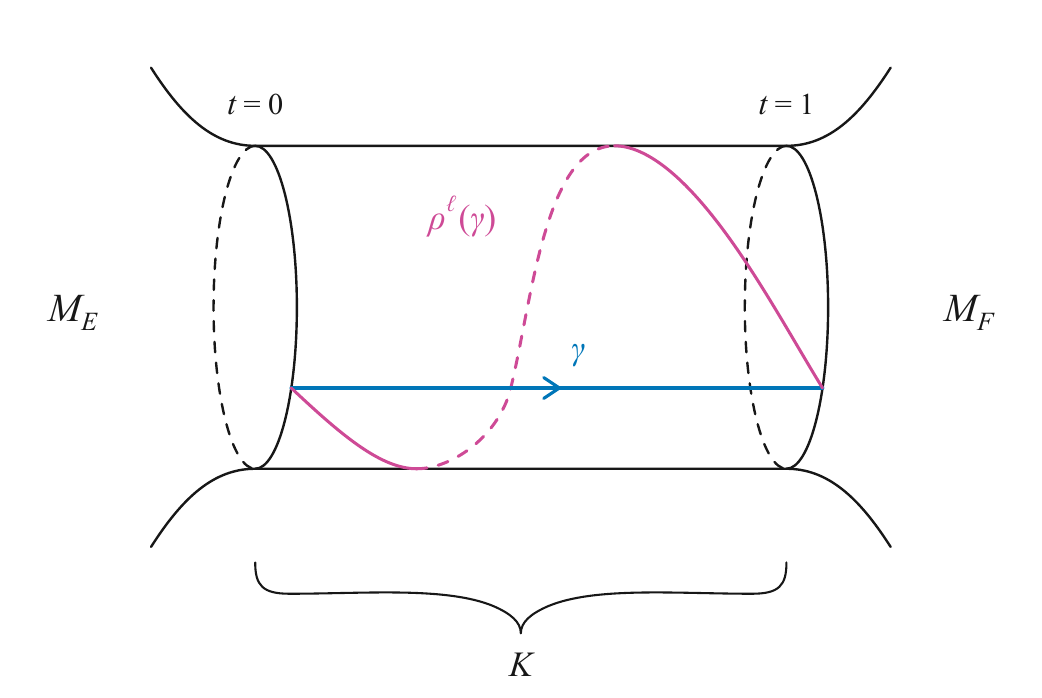}
    \caption{$\rho^{lcm(N_E,N_F)}$ on a cylinder $K$ connecting $M_E$ and $M_F$}
    \label{fig:lcm lemma}
\end{figure}

\begin{lemma}\label{lem:twisting}
For a cylinder $K$ in $M_{E,F}$, 
let $\gamma:[0,1] \to K \subset M$ be a curve that connects $E$ and $F$, defined by $\gamma(t) = (t, 0) \in [0,1]\times \mathbb{R}/\mathbb{Z}$.

Then $\rho^{\lcm(N_E,N_F)}$ takes $\gamma$ to another curve that winds around the cylinder once. Namely, 
$\rho^{\lcm(N_E,N_F)}(\gamma)$ intersects $\gamma$ only at the end points, and $\gamma \ast \overline{\rho^{\lcm(N_E,N_F)}(\gamma)}$ is
isotopic to the middle circle $S^1_{E,F}$.  See Figure \ref{fig:lcm lemma}.

More generally, let $l$ be a multiple of $N_E$. Then, $\rho^l(\gamma)$ intersects $\gamma$ at  $$\lfloor \frac{l}{\lcm(N_E,N_F)} \rfloor +1 \;\; \textrm{points}.$$
Here $+1$ comes from the intersection $\gamma(0) = \rho^{l}(\gamma(0))$.
\end{lemma}
\begin{remark}
$\gamma$ lies strictly in $K$. But for the homotopy formula, the end points are placed on $M_{E}, N_{F}$ that is point-wise fixed by $\rho^{\lcm(N_E,N_F)}$. We can extend $\gamma$ near the ends so that the monodromy is identity in the neighborhood of the end points of $\gamma$.
\end{remark}

In this setting, we have the following formula for a winding number.
\begin{proposition}\label{prop:wind}
The winding number of $\xi_f$ along the middle circle $S^1_{E,F}$ (which is a smoothing of $\gamma \ast \overline{\rho^{\lcm(N_E,N_F)}(\gamma)}$) is
$$\frac{1}{2} \big( CZ_{\rho^{\lcm(N_E,N_F)}}(y) - CZ_{\rho^{\lcm(N_E,N_F)}}(x)\big).$$
\end{proposition}

Let us first prove  Lemma \ref{lem:twisting}.
\begin{proof}[proof of Lemma \ref{lem:twisting}]
Iteration of monodromy $\rho$ generally permutes connected components of cyclinders, and since $l$ is a multiple of $\gcm(N_E,N_F)$, $\rho^l(K)$ returns to the same cylinder $K$. Now, the rotation inside each cylinders can be explicitly written as follows.

\begin{lemma}\cite[Remark 4.6]{de2023arc}
    \label{lemma:lcm lemma in arc conj.}
    In the above setting,  there exists a parametrization of $K$ such that $\rho^l|_K:K \to K$ is explicitly given by  $$\rho^l(t,\theta)=(t,\theta+\frac{la_F}{N_E}(1-t)-\frac{la_E}{N_F}t),$$ where $a_E,a_F$ are the integers satisfying the Bézout identity $\gcd(N_E,N_F)=a_EN_E+a_FN_F$. 
\end{lemma}
We may assume that the parametrization choosen in Definition \ref{defn:cylp} satisfies the above property. 
One can check that a different choice of a Bézout pair $(a_E,a_F)$ still describes the same map, since $\theta$ lies in $\mathbb{R}/\mathbb{Z}$.
%Here, we note that this parametrization does not depend on the choice of $a_E$ and $a_F$: If $(a_E,a_F)$ is a pair of integers satisfying the above Bézout identity, then for any $k\in \bzz$, $(a_E-k\frac{N_F}{\gcd(N_E,N_F)
%},a_F+k\frac{N_E}{\gcd(N_E,N_F)})$ also becomes a Bézout pair. And if we use this new Bézout pair, we see that the only change is which integer is considered to be zero.  (In fact, unnecessary, but with this assumption, it's easier to understand)So, we assume $a_F>0$ for convenience 
We apply the lemma for $\rho^l$ where $l$ is a multiple of $N_E$: 
\begin{itemize}
    \item $t=0$: in the circle $K\cap M_E$, $\theta \mapsto \theta+\frac{la_F}{N_E}  ( \equiv \theta)$
    \item $t=1$: in the circle $K\cap M_F$, $\theta \mapsto \theta-\frac{l a_E}{N_F}.$ 
\end{itemize}
In particular, we have $\frac{la_F}{N_E}-(-\frac{la_E}{N_F})=1$ for $l= \lcm(N_E,N_F)$ (See the figure \ref{fig:lcm lemma}). 
In general, the number of integers between $\frac{la_F}{N_E}$,  $-\frac{l a_E}{N_F}$ (including end points) are exactly $\lfloor \frac{l}{\lcm(N_E,N_F)} \rfloor +1$.
\end{proof}

In order to prove Proposition \ref{prop:wind},  let us first recall the definition of Conley-Zehnder indices.

\subsection{Conley-Zehnder indices}
Conley-Zehnder index is defined by measuring the  winding number along a path of symplectic matrices.
For a fixed point of $\phi$, there is an associated periodic orbit in the  symplectic fibration  $\Phi:T_\phi \to S^1$.
The differential of the symplectic parallel transport along the orbit is used to define the Conley-Zehnder index of the fixed point, but there should
be a suitable reference to measure the winding. This requires the notion of a grading (see \cite{McLean_2019}, Lemma 7.5).

Let $Fr(M,\omega)$ be the symplectic fiber bundle (which is a $Sp(2n)$-bundle) of a $2n$-dimensional symplectic manifold $(M,\omega)$.  Let $\widetilde{Sp}(2n)$ be the universal cover of $Sp(2n)$. In \cite{McLean_2019}, a {\em grading} on $(M,\omega)$ is defined by a $\widetilde{Sp}(2n)$-bundle
$\pi: \widetilde{Fr}(M,\omega) \to M$ together with an
isomorphism $\widetilde{Fr}(M,\omega)\times_{\widetilde{Sp}(2n)}Sp(2n)\simeq Fr(M,\omega)$.
A symplectomorphism $\phi: M \to M$ is {\em graded} if the induced map $\phi_*: Fr(M,\omega) \to Fr(M,\omega)$ can be lifted to maps between
$\widetilde{Fr}(M,\omega)$.

From Section 2b \cite{Sgr}, above grading data is equivalent to the Maslov covering of the Lagrangian Grassmannian. 
Let $\mathcal{L}(\mathbb{R}^{2n},\omega_0) \cong U(n)/O(n)$ be the set of Lagrangian subspaces of the standard $(\mathbb{R}^{2n},\omega_0)$. 
The universal covering $\mathbb{R} \to U(1)$ can be pulled back along the Maslov map $\mathrm{det}^2:\mathcal{L}(\mathbb{R}^{2n}) \to U(1)$
to define the $\infty$-covering $\widetilde{\mathcal{L}}(\mathbb{R}^{2n})$ of $\mathcal{L}(\mathbb{R}^{2n})$. The Maslov map can be also defined by the holomorphic volume form
$(dz_1 \wedge \cdots \wedge dz_n)^{\otimes 2}$ on $\mathbb{C}^n \cong \mathbb{R}^{2n}$ as explained in the introduction.

We have a fiber bundle $\mathcal{L} \to M$, whose fiber  $\mathcal{L}_x$ is the Lagrangian Grassmannian $\mathcal{L}(T_pM, \omega_p)$. One can identify $\mathcal{L}$ with $Fr(M,\omega) \times_{Sp(2n)} \mathcal{L}(\mathbb{R}^{2n},\omega_0)$, and hence a bijective correspondence between a lifting to $\widetilde{Fr}(M,\omega) \to Fr(M,\omega)$ and that of $\widetilde{\mathcal{L}} \to \mathcal{L}$. 
Note that a  loop in $Sp(2n)$ of winding number one induces a loop of winding number two in  $\mathcal{L}(\mathbb{R}^{2n},\omega_0)$.

Now, along the loop $l_x$, we have a symplectic parallel transport and if $\phi$ is graded, it induces a map
$\widetilde{l_x}: \widetilde{Fr}(M,\omega)_x \to  \widetilde{Fr}(M,\omega)_x$. If $\phi$ fixes a neighborhood of $x$, it is locally an identity map on $Fr(M,\omega)_x$, but
its lifting to $\widetilde{Fr}(M,\omega)_x$ have different end points which induces a loop in $Sp(2n)$.  Its winding number is half of the Conley-Zehnder index of $l_x$.

Along the loop $\gamma \ast l_y \ast \overline{\phi(\gamma)}$ in Lemma \ref{lem:homotopy}, we proceed as follows.
Along the path $\gamma$, we can define a canonical map of frame bundles $Fr(M,\omega)_{\gamma(0)} \to Fr(M,\omega)_{\gamma(1)}$.
(Since $M$ is a surface, it is enough to specify how a non-zero vector is sent, and in our case, we may use the unit tangent vectors along $\gamma$.) 
This can be lifted to maps on $\widetilde{Fr}(M,\omega)$. Along the path $\overline{\phi(\gamma)}$, we have the lift in the same way.
To concatenate, we need to reverse the direction of tangent vectors at both ends. At $\gamma(1)$, we take positive half twist ($e^{2\pi i t} \gamma'(1)$ for $ 0 \leq t \leq 1/2$)
and at $\overline{\phi(\gamma)}(1)=x$, we take the negative half twist by multiplying $e^{-2\pi i t}$.
Then the concatenation of lifts along $\gamma, l_y$ and $ \overline{\phi(\gamma)}$ using the above two half twists should be homotopic to that of $\widetilde{l_x}$ from  Lemma \ref{lem:homotopy}.

Therefore, the concatenation of lifts along $\gamma$ and  $\overline{\phi(\gamma)}$ using half twists, have different end points in $\widetilde{Fr}(M,\omega)_x$, and its difference induces a loop in $Sp(2)$ 
whose winding number is 
\begin{equation}\label{czw}
\frac{1}{2}\big(CZ(l_x) - CZ(l_y)\big).
\end{equation}

Now, we modify the concatenation of $\gamma$ and $\overline{\phi(\gamma)}$ near the ends to obtain a smooth immersion. 
We may assume that $\gamma\mid_{[0,\epsilon]} \cap U_x$ and $\gamma \mid_{[1-\epsilon,1]} \cap U_y$ are straight line segments.
We make a small isotopy of $\phi(\gamma)$ near the ends so that $\phi(\gamma)\mid_{[0,\epsilon]}$ (resp.  $\phi(\gamma)\mid_{[1-\epsilon,1]}$)
lies a little below the segment $\gamma\mid_{[0,\epsilon]}$ (resp. above the segment $\gamma \mid_{[1-\epsilon,1]}$).
Now, we further stretch at both ends to be the shape $\subset$ (resp. $\supset$) near $[0,\epsilon]$ (resp. $[1-\epsilon,1]$)
so that we can connect the deformed curve $\widetilde{\phi(\gamma)}$ of $\phi(\gamma)$ smoothly to the curve $\gamma$. Concatenation of 
$\gamma$ and orientation reversal of $\widetilde{\phi(\gamma)}$ gives the closed (possibly immersed) curve $\Gamma$ in $M$.
Note that the modification is compatible with the two half-twists described above.

Now, the lift of $\widetilde{Fr}(M,\omega)$ along the closed curve $\Gamma$ may not be closed and have different end points in $\widetilde{Fr}(M,\omega)_x$,
with its winding number \eqref{czw}. Now, $\Gamma$ is a Lagrangian immersion into $M$, and the winding number  \eqref{czw}
is nothing but the half of the winding number from the lifts of Lagrangian Grassmannian $\mathcal{L}$. Now via isotopy, $\Gamma$ may be regarded as a curve in 
$f^{-1}(t) \cap B_\epsilon(0)$, and such a winding number can be measured using the holomorphic volume form $\Omega$.

On the other hand, from the proof of Lemma \ref{lem:wg}, negative one half of this winding number of Lagrangian Grassmannian from $\Omega$ is the winding number of the vector field $\xi_f$ along $\Gamma$, which is
 $\frac{1}{2} \cdot \big(CZ_\phi(y) -  CZ_{\phi}(x)\big).$
This proves the proposition.

\section{Embedded resolutions and winding numbers}
We give three applications of the winding number formula in the previous section.
First, we give  a geometric proof of the  well-known identity between numerical data of the resolution for curve
singularities.  Second, we check the case where the winding number is already known.
Third, we will apply the formula for $A_3$-chain of divisors in the resolution.

\subsection{Numerical identity of embedded resolution}
Given an embedded resolution of a plane curve singularity, suppose that an exceptional divisor $E$ intersects with divisors $E_1,\dots, E_k$, and has no intersection with any other divisors. 
Denote by $N_i, N$ the multiplicities and $\nu_i, \nu$ the log discrepancies of $E_i$ and $E$. 
We recall the following basic identity, first proved by Loeser \cite{Loe}.
\begin{thm}\label{problem 1}
For $i=1, \dots, k$, let $\alpha_i:=\nu_i-\frac{\nu}{N}N_i.$ Then we have $$\sum_{i=1}^k\alpha_i=k-2.$$
\end{thm}
Surprisingly, this identity can be proved by the Poincaré-Hopf theorem together with the homotopy formula in the previous section. 
The first hint is given by $k-2$, the negative of the Euler characteristic of $E^\circ=E \setminus (\cup E_i)$, which is a
$k$-punctured sphere. 
But the actual Poincaré-Hopf theorem will be applied to a covering $\widetilde{E^\circ}$ of $E^\circ$.

Let us also recall the following Conley-Zehnder index computation of \cite{McLean_2019}:
\begin{thm}[\cite{BP}, Proposition 7.4]     
Let $E$ be an exceptional divisor with numerical data $(N_E, \nu_E)$.  For a non-negative integer $s$, if $N_E$ divides $s$, then
$\rho^s$ fixes $M_E$, and the Conley-Zehnder index of each point in $M_E$ is $CZ_s(M_E)=2s(\frac{\nu_E}{N_E}-1).$
\end{thm}
\begin{remark}
Here  we use the convention of \cite{BP}. 
The convention of \cite{McLean_2019} and  \cite{BP}
are different due to the choice of a  trivialization of $T^*\mathbb{C}^* \to \mathbb{C}^* \times \C$, which affects the trivialization of vertical canonical bundle obtained from
that that of the canonical bundle.
\end{remark}

Let us prove Theorem \ref{problem 1}. 
 
\begin{proof}[proof of Theorem \ref{problem 1}]
Let $d_i :=\gcd(N_i,N)$ and $l_i:=\lcm(N_i,N)$  for each $i=1,\dots,k$. From the above considerations, we have
$$ \alpha_i = N_i(\frac{\nu_i}{N_i}-\frac{\nu}{N})  =\frac{N_i}{l_i}l_i(\frac{\nu_i}{N_i}-\frac{\nu}{N})  
=\frac{d_i}{N}\cdot \frac{1}{2}(CZ_{l_i}(M_{E_i})-CZ_{l_i}(M_{E})) =   \frac{d_i \cdot w_i}{N},$$where $w_i$ is the winding number of $\xi_f$ along the generating circle of one of $d_i$ cylinders connecting $M_E$ and $M_{E_i}$, relative to the orientation $\partial M_E$. 
 
Now, the subset $M_E \subset M$ is a  covering space of degree $N$ on $E^\circ$, which is a $k$-punctured sphere.
Here $M_E$ has $d:=\gcd(N,\{N_i\}_{i=1}^k)$ connected components. 
So, we have
$$- \chi(M_E) = - N \chi (E^\circ) = N(k-2).$$
The subset $M_E$ and $M_{E_i}$ is connected by $d_i$ cylinders, hence $M_E$ is a Riemann surface with $\sum_{i=1}^k d_i$ boundary components. 
The Poincaré-Hopf theorem for $M_E$ tells us that  $- \chi(M_E) = N(k-2)$ equals the sum of the winding numbers at the boundary of the non-vanishing vector field $\xi_f$:
$$ \sum_{i=1}^k d_i \cdot w_i  = N \sum_{i=1}^k \alpha_i$$
This proves the theorem.
\end{proof}

\subsection{Boundaries of Brieskorn-Pham Milnor fibers}
As a second illustration, we apply this formula for the Milnor fiber $M$ of Brieskorn-Pham $F_{p,q}$ for relatively prime integers $p,q$.
There is a unique rupture divisor for $F_{p,q}$ which has multiplicity $pq$ and log discrepancy $p+q$. The strict transform has multiplicity 1 and log discrepancy 1,
and is adjacent to the rupture divisor.

Let $x$ be a point at  the rupture divisor and $y$ be in the boundary of the Milnor fiber.
The curve $\Gamma$ in this case is smoothly isotopic to the boundary of $M$ with the same orientation. Hence  winding number of the vector field $\xi_f$ along $\Gamma$ is given by the Poincar\'e-Hopf theorem (Lemma \ref{cor:PH}) and it is $- \chi(M) = 2g-1 = (p-1)(q-1) -1 = pq -p - q$.

On the other hand, for the $pq$-iterates of the monodromy, $\rho^{pq}$, the difference of Conley-Zehnder indices are given by
 $$\frac{1}{2} \big( CZ_{\rho^{pq}}(y) - CZ_{\rho^{pq}}(x)\big) = \frac{1}{2}  ( 2pq \cdot 1 - 2 \frac{pq}{pq} \cdot (p+q)) = pq - p -q.$$ 
 
\subsection{Winding numbers from $A_3$-chain of divisors}
Let $E_1,E_2,E_3$ be a linear chain of exceptional divisors from the embedded resolution of singularity, and
let $N_1,N_2,N_3$ be their multiplicities of $f$. We introduce a notation $l_{ij} = \lcm(N_i,N_j)$.
We denote by  $M_1,M_2,M_3$ the region of radius zero Milnor fiber corresponding to
$E_1,E_2,E_3$, and $M_{i(i+1)}$ be the connecting region between $M_{i}$ and $M_{i+1}$ given by the disjoint union of cylinders.

Recall that the homotopoy in Lemma \ref{lem:homotopy} holds even for an embedded path $\gamma:[0,1] \to M$
$\gamma(0)=x \in M_1, \gamma(1)=y \in M_3$. For simplicity, we assume that  $\gamma(t) \in M_{12} \cup M_2 \cup M_{23}$ for $t \in (0,1)$.
Hence the same argument as in the previous section can be used to compute the winding number of $\xi_f$ along  $\Gamma$, which
is smoothing of $ \gamma \ast \overline{\rho^{l_{13}}(\gamma)}$ since $\rho^{l_{13}}$ fixes $x$ and $y$.
But $\Gamma$ is an immersed curve and in general has many self intersections.

If we assume that $\rho^{l_{13}}(\gamma)$ and $\gamma$ do not intersect in the interior of $M_2$, then
we  may obtain an embedded curve component by taking surgeries at intersections in $M_{12}$ and $M_{23}$.
Choose a parametrization of each cylinder $K$ of  $M_{i(i+1)}$ as in Definition \ref{defn:cylp}. 
The middle circle $\{\frac{1}{2}\} \times S^1$  in  each cylinder $K$ of  $M_{i(i+1)}$  is  denoted by $S^1_{i(i+1)}$.  Its orientation agrees with that of $\partial M_i$. 

Following the proof of Lemma \ref{lem:twisting}, winding number formula for the resulting embedded component is given as follows.
\begin{proposition}\label{prop:3div}
Let $E_1,E_2,E_3$ be a linear chain of exceptional divisors. let $m$ be a multiple of $l_{13}$, and suppose that $N_2$ does not divide $m$.
Further suppose that $\rho^{m}(\gamma)$ does not intersect with $\gamma$ in the interior of $M_2$. Then,
$\gamma \ast \overline{\rho^{m}(\gamma)}$ can be smoothed into 
$$\lfloor \frac{m}{l_{12}} \rfloor + 1 + \lfloor \frac{m}{l_{23}} \rfloor$$
embedded circles. The first $\lfloor \frac{m}{l_{12}} \rfloor$ (resp. the last  $\lfloor \frac{m}{l_{23}} \rfloor$) components lies in $M_{12}$ (resp. $M_{23}$) each of which are isotopic to $S^1 = S^1_{12}$ (resp. $S^1_{23}$) of connecting cylinders. The embedded curve in the middle has a winding number
$$ \frac{1}{2} \cdot \big(CZ_{\rho^m}(y) -  CZ_{\rho^m}(x)\big) - \lfloor \frac{m}{l_{12}} \rfloor w(S^1_{12}) -  \lfloor \frac{m}{l_{23}} \rfloor w(S^1_{23})$$
\end{proposition}

\begin{figure}
    \centering
    \includegraphics[width=0.4\linewidth]{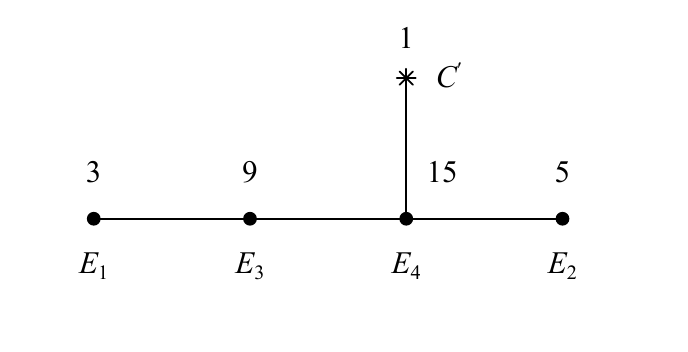}
    \caption{The minimal resolution of $x^5+y^3$}
    \label{fig:graph35}
\end{figure}

Before we explain how we achieve the condition that  $\rho^{m}(\gamma)$ does not intersect with $\gamma$ in the region $M_2$,
let us give an example of Brieskorn-Pham case $F_{5,3}$ whose resolution graph is given in Figure \ref{fig:graph35}.
We denote the strict transform $C'$ by $E_0$, and the above construction also works including $E_0$ as well.
Here the log discrepancies of $E_0,E_1,E_2,E_3,E_4$ are given by $1,2,3,5,8$ respectively.

Consider the linear chain $ (E_0,E_4,E_2)$. We have $l_{02}=5$.
Now, $N_4=15$ does not divide $5$. We will later choose $\gamma$ so that $\rho^{5}(\gamma)$ does not intersect $\gamma$ in $M_4$. Hence we can apply the above proposition.
We have $l_{04} =15,\,l_{42}=15$, and $\lfloor \frac{5}{15} \rfloor = 0$.
Thus $\gamma \ast \overline{\rho^{5}(\gamma)}$ can be smoothed into an embedded curve $C_1$ with winding number 
$$ \frac{1}{2} \cdot \big( CZ_{5}(y) -  CZ_{5}(x)\big) =  5 \big( \frac{3}{5} - 
\frac{1}{1} \big) =  -2.$$

Consider the linear chain $(E_0,E_4,E_3)$. We have $l_{03}=9$.
Now, $N_4=15$ does not divide $9$. We can choose $\gamma$ so that $\rho^{9}(\gamma)$ does not intersect $\gamma$ in $M_4$. And we observe that $l_{04} =15,\,l_{43}=45$, and
$ \lfloor \frac{9}{15} \rfloor = 0,\,\lfloor \frac{9}{45} \rfloor = 0$.
Thus, $\gamma \ast \overline{\rho^{9}(\gamma)}$ can be smoothed into an embedded curve $C_2$ with winding number 
$$ \frac{1}{2} \cdot \big( CZ_{9}(y) -  CZ_{9}(x)\big) =  9 \big( \frac{5}{9} - 
\frac{1}{1} \big) =  -4$$

For the linear chain $(E_3,E_4,E_2)$, we cannot apply the
proposition because $N_4=15$ divides $l_{3,2}=\lcm(N_3,N_2)=45$.

%For the linear chain $(E_a,E_b,E_c) = (E_1,E_3,E_4)$,
% $l_{ac} = 15, l_{ab} =27, l_{bc}=45,  \lfloor \frac{15}{27} \rfloor = 0,  \lfloor \frac{15}{45} \rfloor = 0$.
% But  $\gamma \ast \overline{\rho^{15}(\gamma)}$ has an additional intersection in $N_2$.
% Hence the proposition does not directly apply. But one can check that $\gamma \ast \overline{\rho^{15}(\gamma)}$ can be smoothed into two embedded circles with the total winding number 
%$$ \frac{1}{2} \cdot \big( CZ_{15}(y) -  CZ_{15}(x)\big) =  15 \big( \frac{8}{15} - 
%\frac{2}{3} \big) = -2.$$
%This is correct since each   embedded curve bound a disk (including the $E_1$-disk), hence the winding number is given by $- \chi (D^2) = -1$. 

\subsection{Combinatorial Brieskorn-Pham Milnor fiber}
\label{Combinatorial Brieskorn-Pham Milnor fiber}
Let $E_1,E_2,E_3$ be $A_3$-chain of divisors, such that $E_2$ is a rupture divisor. Now, we explain how to choose $\gamma$ in the middle $M_2$ so that  $\rho^{l_{13}}(\gamma)$ does not intersect $\gamma$ therein.

 \begin{figure}[h]
    \centering
    \includegraphics[width=0.7\linewidth]{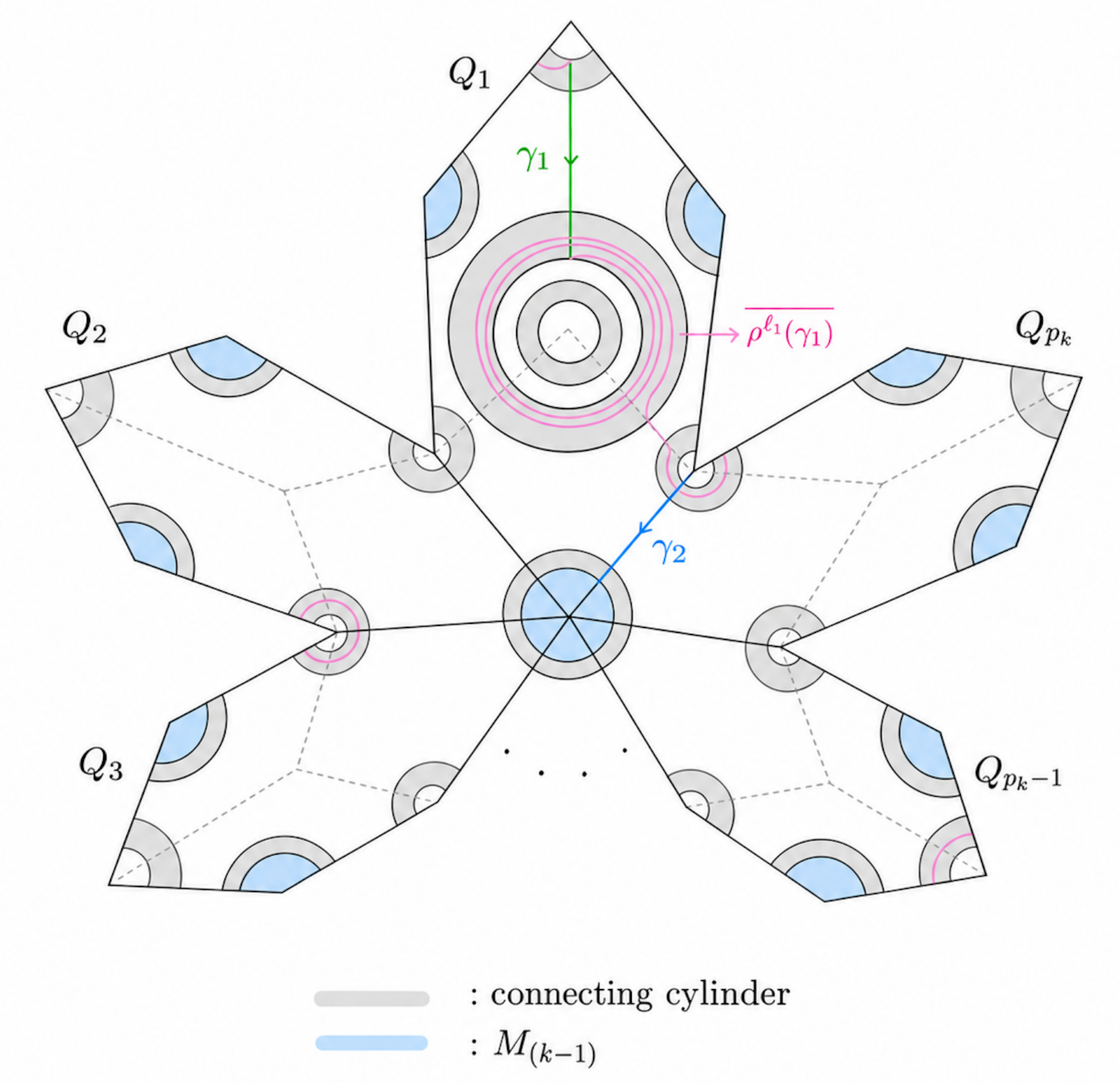}
    \caption{$\gamma_1$, $\gamma_2$ and $\rho^{l_1}(\gamma_1)$ in the Brieskorn-Pham Milnor fiber}
    \label{fig:35}
\end{figure}

For this, we will use the following particular combinatorial model of $F_{p,q}$-Milnor fiber, (see \cite{CCJ} for more details and generalizations for invertible curve singularities). 
In short, it is  \textit{`a planar figure  tessellated into  polygons with a gluing rule on the boundary.'}
This model has the benefit that the $\bzz/p\bzz \oplus \bzz/q\bzz$-action given by the weights is easily seen. 
Namely, consider $p$-copies of $2q$-gon, glued cyclically at the origin, to form a $2p(q-1)$-gon. 
This has an action of $\bzz/p\bzz$, which cyclically permutes the copies of $2q$-gons (by a rotation), and an action of $\bzz/q\bzz$, rotating the interior of each $2q$-gons simultaneously.
The consistency condition of $\bzz/q\bzz$-action for a shared edge of two $2q$-gons gives a natural boundary identification rule, which we call the $\pm(2q-1)$ gluing rule.
One may put a boundary circle on every other vertices  $2q$-gons (the ones that do not include the center of the entire planar figure). Then, the $\pm(2q-1)$ gluing rule means that an edge counterclockwise next to the boundary circle is glued with the edge $(2q-1)$ steps counterclockwise from it. 
And for an edge clockwise next to the boundary circle, it is glued with the edge $(2q-1)$ steps clockwise from it.  
This is the combinatorial model of the $F_{p,q}$-Milnor fiber. 
By cutting and pasting, one can check that this can be viewed as $q$-copies of $2p$-gons with the $\pm(2p-1)$ gluing rule as well.  
We number $p$-copies of $2q$-gons in counterclockwise order, and denote them by $Q_1,\dots, Q_{p}.$ We also number $q$-copies of $2p$-gons in counterclockwise order, and denote by $P^1,\dots, P^{q}$.

Let us now assume that $p,q$ are relatively prime. 
Then, Milnor fiber has a single boundary component, which is given by gluing boundary circles. 
And $\Z/p\Z$ and $\Z/q\Z$ fixed points in the Milnor fiber are given by vertices (that are not punctures) and centers of $2q$-gons respectively. 
Now, we will take real blowup at each $\Z/p\Z$ and $\Z/q\Z$-fixed points.  There are $q$-circles from  $\Z/p\Z$-fixed points and $p$-circles from $\Z/q\Z$-fixed points. 

We now return to our original setting and consider the case in which $E_2$ is a rupture divisor corresponding to $(p,q)$ Brieskorn-Pham type. 
Recall that those circles at fixed points are the loci where neighboring $M_E$ are glued via cylinders.
In Figure \ref{fig:35}, these connecting cylinders are colored grey.
This is a model for a connected component of $M_{2}$.
We suppose that along $\partial M_{p,q}$,  $M_{1}$ is glued, and along the blowups at  the centers of  $2q$-gons, 
$M_{3}$ is glued.
\begin{definition}\label{defn:gamma}
We define $\gamma_1$ as a ray in $2q$-gon $Q_1$ from outer circle toward the center which ends at a point in $M_3$ as in Figure \ref{fig:35}. We may assume that $\gamma_1$ in the cylindrical region have constant $\theta$-value.
\end{definition}

Now, if $M_2$ consists of $I$ connected components and $I$ divides an integer $l$, the restriction of $\rho^l$ to $M_2$, is given by $\frac{l}{I}$-th iterate of $\Z/pq\Z$-action.
% Now, $\rho^l$ when restricted to $M_2$(i.e. away from the gray regions) is given by $l$-th iterate of $\Z/pq\Z$-action. 
If $\frac{l}{I}$ is not a multiple of $pq$,  $\rho^l(\gamma_1)$ goes to a different line segment, and hence $\rho^l(\gamma_1)$ and $\gamma_1$ does not intersect at $M_2$. (In the case of $I\nmid l$, they clearly do not intersect.) %For readers convenience, we illustrated the image of $\gamma$ and $\rho^5(\gamma)$ in the figure for $M_{5,3}$.
See Figure \ref{fig:35} for an illustration of $\gamma_1$ and $\rho^{l_1}(\gamma_1)$.
We will later apply the same construction to $\gamma_2$ as well.

 \begin{figure}
    \centering
    \includegraphics[width=0.7\linewidth]{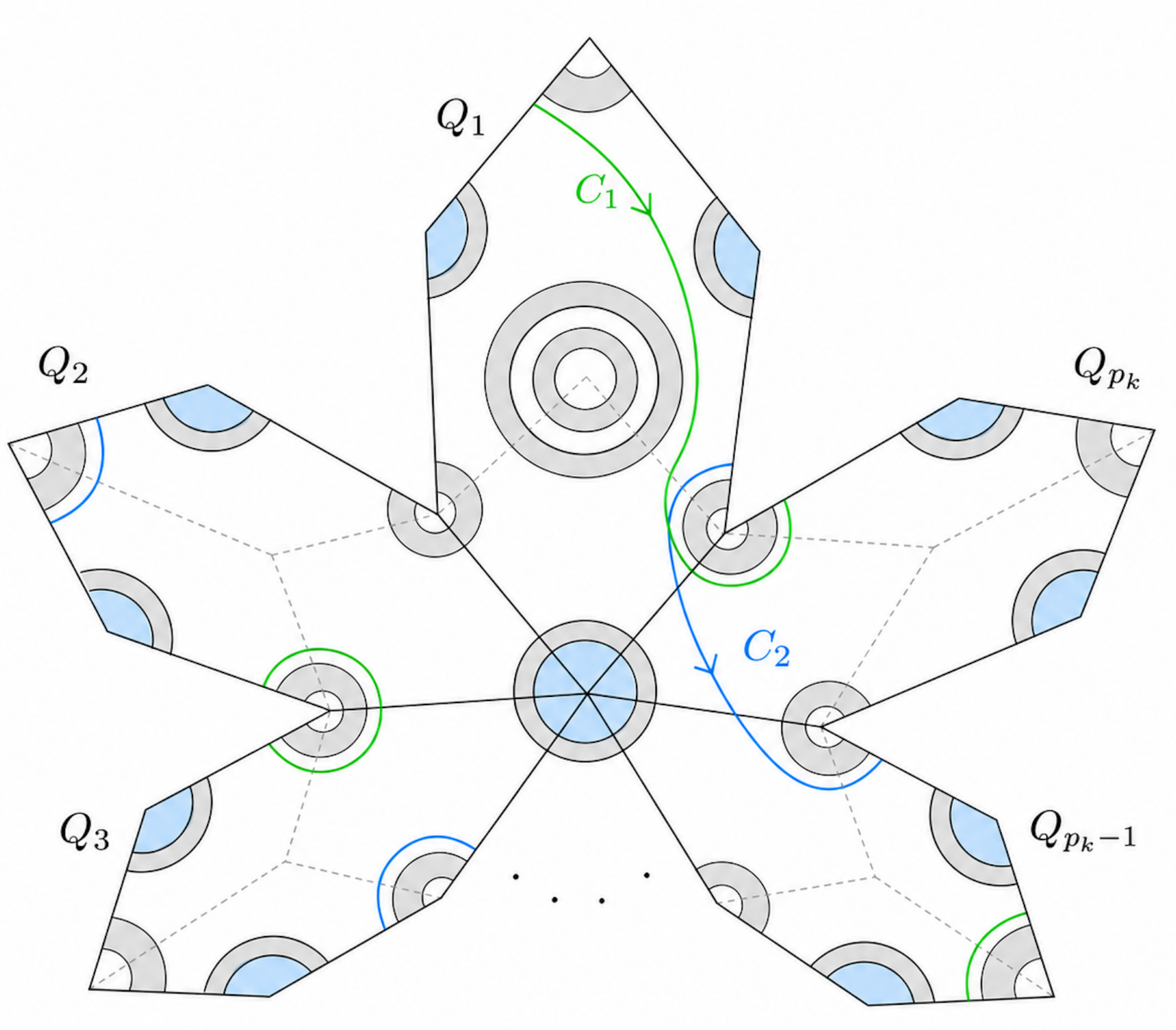}
    \caption{$C_1$ and $C_2$ in the Brieskorn-Pham Milnor fiber}
    \label{fig:C1C2}
\end{figure}

\section{Geometric vanishing cycles and rupture divisors}\label{sec:rv}
In this section, we will show that there are many vanishing cycles that lie inside $M_E$ for any rupture divisor $E$ of an irreducible plane curve singularity $f$ at the origin.

In the case of $ADE$ singularities (irreducible ones are $A_n$ for $n$ even, $E_6,E_8$), explicit cycles that are members of distinguished collection of
vanishing cycles are known (see \cite{CJK} and the references therein, where the classification of geometric vanishing arcs are given. Their variation images become the desired geometric vanishing cycles). In these cases, geometric vanishing cycles can be chosen so that they lie in $M_E$ for the unique rupture divisor $E$. So we may assume that $f$ is not an $ADE$-singularity from now on. It is not hard to
check that the genus of the Milnor fiber is now bigger than $4$, so that the Theorem \ref{thm:PS} of Portilla Cuadrado and Salter can be applied. Hence an embedded curve $\gamma$ is a geometric vanishing cycle if and only if the winding number of $\xi_f$ along $\gamma$ vanishes.

In the previous section, for $F_{5,3}$, we have obtained two curves $C_1$ and $C_2$ with winding numbers $(-2)$ and $(-4)$. We can proceed similarly for any rupture divisor to obtain two embedded curves $C_1$ and $C_2$ as $M_{R(k)}$ is  made from $M_{p_k,q_k}$ Brieskorn-Pham Milnor fiber.  We will prove that $C_1$, $C_2$ themselves have non-vanishing winding numbers in general and hence are not vanishing cycles.

Now, to obtain a connected embedded curve with a vanishing winding number, one may wonder if a suitable surgery of copies of $C_1$ and (possibly orientation reversal of) $C_2$ can be used.  We will show that this is possible with  a careful choice of $C_1$ and $C_2$, and obtain a desired geometric vanishing cycle. Any monodromy image of a geometric vanishing cycle is again a vanishing cycle, and it is not hard to check that we can choose (as many as necessary) geometric vanishing cycles for rupture divisors so that they form a basis of $H_1(M;\mathbb{Q})$.

\subsection{Choosing $C_1$ and $C_2$ within a given rupture divisor}
Let $E_{R(k)}$ be the $k$-th rupture divisor corresponding to $(p_k,q_k)$ of
the link type. 
The corresponding region of  the Milnor fiber $M_{R(k)}$ has $I_k$ connected components, each modeled on
 the  Brieskorn-Pham Milnor fiber $M_{p_k,q_k}$ (with real blowups at fixed points).

 \begin{figure}
    \centering
    \includegraphics[width=0.5\linewidth]{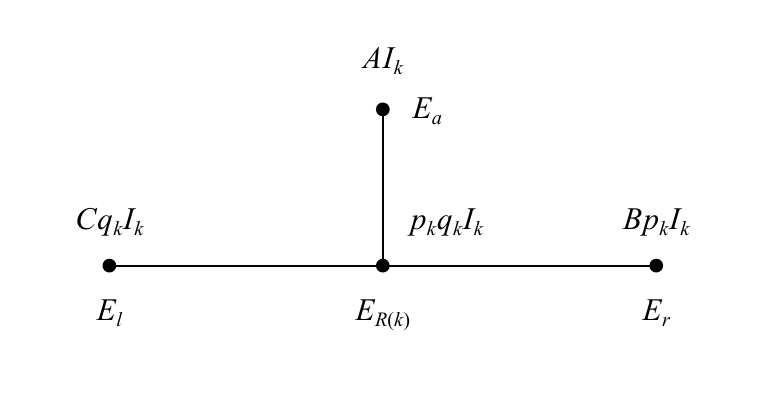}
    \caption{A part of resolution graph containing $E_{R(k)}$}
    \label{fig:Rk}
\end{figure}

Consider a part of the resolution graph that is adjacent to the vertex $R(k)$ as in Figure \ref{fig:Rk}.
Here, we denote by $E_a, E_r$, and $E_l$, the divisors that are immediately above, right and left of $E_{R(k)}$(and adjacent to it).
If there are no further divisors to the left of $E_{R(k)}$, there exists a divisor which is below of $E_{R(k)}$(and adjacent to it),
and we still denote it by $E_l$ for convenience. $E_{R(k)}$ is also denoted by $E_k$ for convenience.

From the discussions in Section \ref{sec:RA}, the multiplicities of $E_k, E_a,E_r,E_l$, denoted by $N_k,N_a,N_r,N_l$, are all multiples of $I_k$ (which
is the number of connected components of $M_{E_{R(k)}}$).   
We can write $$N_k = p_kq_kI_k, N_a = AI_k, N_r=Bp_kI_k, N_l = Cq_kI_k$$
where $A,B,C$ are natural numbers. 
If $E_a$ is not a strict transform, the following holds.  
\begin{enumerate}
\item $A > p_kq_k$ and  $\gcd(A, p_kq_k)=1$.
\item $B< q_k$ and $ \gcd(B,q_k)=1$.
\item $C< p_k$ and $ \gcd(C,p_k)=1$.
\end{enumerate}
In the case that $E_a$ is a strict transform, we have $A=I_s=1$ and hence $\gcd(A,p_kq_k)=1$, and (2),(3) above still holds.

These inequalities follow from the fact that multiplicities increase as we move toward the strict transform (excluding the case of strict transform). Conditions on $\gcd$  follow from the topology of the Milnor fiber
explained in Section \ref{sec:RA}.

Let us explain how to define the embedded curve $C_1$ using the linear chain $(E_a,E_k,E_r)$.

Let $l_1=\lcm(N_a,N_r)$ and note that $N_k$ does not divide $l_1$ since $q_k$ is relatively prime to both $A$ and $Bp_k$. Hence, we may apply Proposition \ref{prop:3div} to $(E_a,E_k,E_r)$ for the iterate $\rho^{l_1}$ and obtain a closed connected embedded curve as well as its winding number.  But to make the resulting curve have easiest geometry,  we will take another iterate $\rho^{R_{1q}^*l_1}$, where $R_{1q}^*$ is chosen from the following lemma.
\begin{lemma}\label{lem:r1q}
There is a unique natural number $R_{1q}^*$ (which lies in $(0,q_k)$) which satisfies
\begin{equation}\label{eq:r1q}
 \frac{R_{1q}^* l_1}{I_k} \equiv -1 \;\; \mathrm{mod} \; q_k, \;\;\;\; \frac{R_{1q}^* l_1}{I_k} \equiv 0 \;\; \mathrm{mod} \; p_k.
\end{equation}
\end{lemma}
\begin{proof}
 First, we can define the remainder $R_1$ from $l_1/I_k$ modulo $p_kq_k$ so that $0 < R_1 < p_kq_k$ and
$$R_1 \equiv \frac{l_1}{I_k} \;\; \mathrm{mod} \; p_kq_k.$$
Note that $R_1 \equiv 0 \;\; \mathrm{mod} \; p_k$, and $\gcd(R_1,q_k)=1$.

Now, we define the remainder $R_{1q}$ from $R_1$ modulo $q_k$ so that $0 < R_{1q} < q_k$ and 
$$R_{1q} \equiv R_1 \;\; \mathrm{mod} \; q_k.$$
Note that we still have $\gcd(R_{1q}, q_k)=1$. Therefore, there is a natural number $R_{1q}^*$ (which lies in $(0,q_k)$), satisfying
$R_{1q} \cdot R_{1q}^* \equiv -1 \;\; \mathrm{mod} \; q_k$. This also satisfies the desired equivalences \eqref{eq:r1q}.
\end{proof}

\begin{definition}[Curve $C_1$]
We apply Proposition \ref{prop:3div} to $(E_a,E_k,E_r)$ for the iterate $\rho^{R_{1q}^*l_1}$ with $\gamma$
which is defined as in Definition \ref{defn:gamma}, and the resulting embedded curve is denoted by $C_1$.
\end{definition}
Note that the assumptions of Proposition \ref{prop:3div} are satisfied as follows. First $N_2$ does not divide $R_{1q}^*l_1$, since $q_k$ does not divide $l_1$.
By \eqref{eq:r1q},  $\rho^{R_{1q}^*l_1}(\gamma)$ is a $2\pi/{q_k}$-clockwise rotation of $\gamma$ inside the $2q_k$-gon $Q_1$, and hence  $\rho^{R_{1q}^*l_1}(\gamma)$ does not intersect $\gamma$ away from the cylindrical regions.

Similarly we define an embedded curve $C_2$ using the linear chain $(E_a,E_k,E_l)$.

Let $l_2 = \lcm(N_a,N_l)$. Note that $N_k \nmid l_2$ since $p_k$ is relatively prime to both $A$ and $Cq_k$. By applying Lemma \ref{lem:r1q} for $l_2$ (instead of $l_1$) and changing the role of $p_k$ and $q_k$, we obtain a unique natural number $R_{2p}^*$ (which lies in $(0,p_k)$) which satisfies
\begin{equation}\label{eq:r2p}
 \frac{R_{2p}^* l_2}{I_k} \equiv -1 \;\; \mathrm{mod} \; p_k, \;\;\;\; \frac{R_{1p}^* l_2}{I_k} \equiv 0 \;\; \mathrm{mod} \; q_k.
\end{equation}
\begin{definition}[Curve $C_2$]
We apply Proposition \ref{prop:3div} to $(E_a,E_k,E_l)$ for the iterate $\rho^{R_{2p}^*l_2}$ with $\gamma_2$
where $\gamma_2$ defined as in Definition \ref{defn:gamma} and Figure \ref{fig:35} for the $2p_k$-gon $P^1$, and the resulting embedded curve is denoted by $C_2$.
\end{definition}

\subsection{Nonvanishing of the winding numbers of $C_1$ and $C_2$.}
\begin{proposition}\label{prop:wnz}
The winding numbers of $C_1$ and $C_2$  in $M_{R(k)}$ are non-zero, except when $(p_k,q_k)=(3,2)$.
The case $(p_k,q_k)=(3,2)$ can only occur when $k=1$ because of the inequality $p_k>p_{k-1}q_{k-1}q_k$ from Definition \ref{defn:pq}. In this case, $\wind(C_1)=\wind(C_2)=0$ holds. 
\end{proposition}
\begin{remark}
Curves $C_1$ and $C_2$ from different iterates of $\rho$ (such as $\rho^{l_1}$ and $\rho^{l_2}$) also has non-vanishing winding numbers.
The combinatorics involved in the proof are more involved and as we do not need it, we omit the proof in such cases.
\end{remark}

%Remark that the case $(p_k,q_k)=(3,2)$ is possible only when $k=1$ by the inequality $p_k>p_{k-1}q_{k-1}q_k$ obtained from the Definition \ref{defn:pq}. And in this case, both $\wind(C_1)$ and $\wind(C_2)$ are actually zero. See the paragraph .
\begin{proof}
We will prove it using the Poincar\'e-Hopf Theorem.

Let us first discuss the case of $C_1$.
Since $C_1 \subset M_{p_k,q_k}$, we apply $\Z/q_k\Z$-action and obtain $q_k$-copies of $C_1$. See the left one in the Figure \ref{fig:q-gon}.
Recall that  a generator of $\Z/q_k\Z$-action is given by $\rho^{p_kI_k}$. 
If we assume that $C_1$ has a vanishing winding number, so does $q_k$-copies of $C_1$ (because $\rho$ is graded symplectomorphism).

Now, we  take surgeries at intersections between these copies and obtain a union of embedded curves, whose sum of winding numbers still vanish.
Now the surgery gives one embedded circle of clockwise orientation in the interior of $2q_k$-gon, and several (say $a>0$) circles that winds around the boundary of $\partial M_{(k)}$ with the opposite orientation. 

By Lemma \ref{cor:PH}, we should have 
$$ 1 \chi (D^2) + a \cdot \chi (M_{(k)}) =0.$$
But the Euler-characteristic $\chi (M_{(k)}) = 1-2g$ is less than $-2$  as we excluded the case of $(3,2)$. 
Hence the equation does not hold and this gives a contradiction.

Let us  discuss the case of $C_2$. We proceed similarly but recall that for each $2p_k$-gon, after the real blowup at the center, a Milnor fiber $M_{(k-1)}$ of link type $\{(p_i,q_i)\}_{i=1}^{k-1}$ is glued there.

\begin{figure}[h]
    \centering
%    \begin{subfigure}[b]{0.4\textwidth}
%        \centering
       \includegraphics[width=0.7\linewidth]{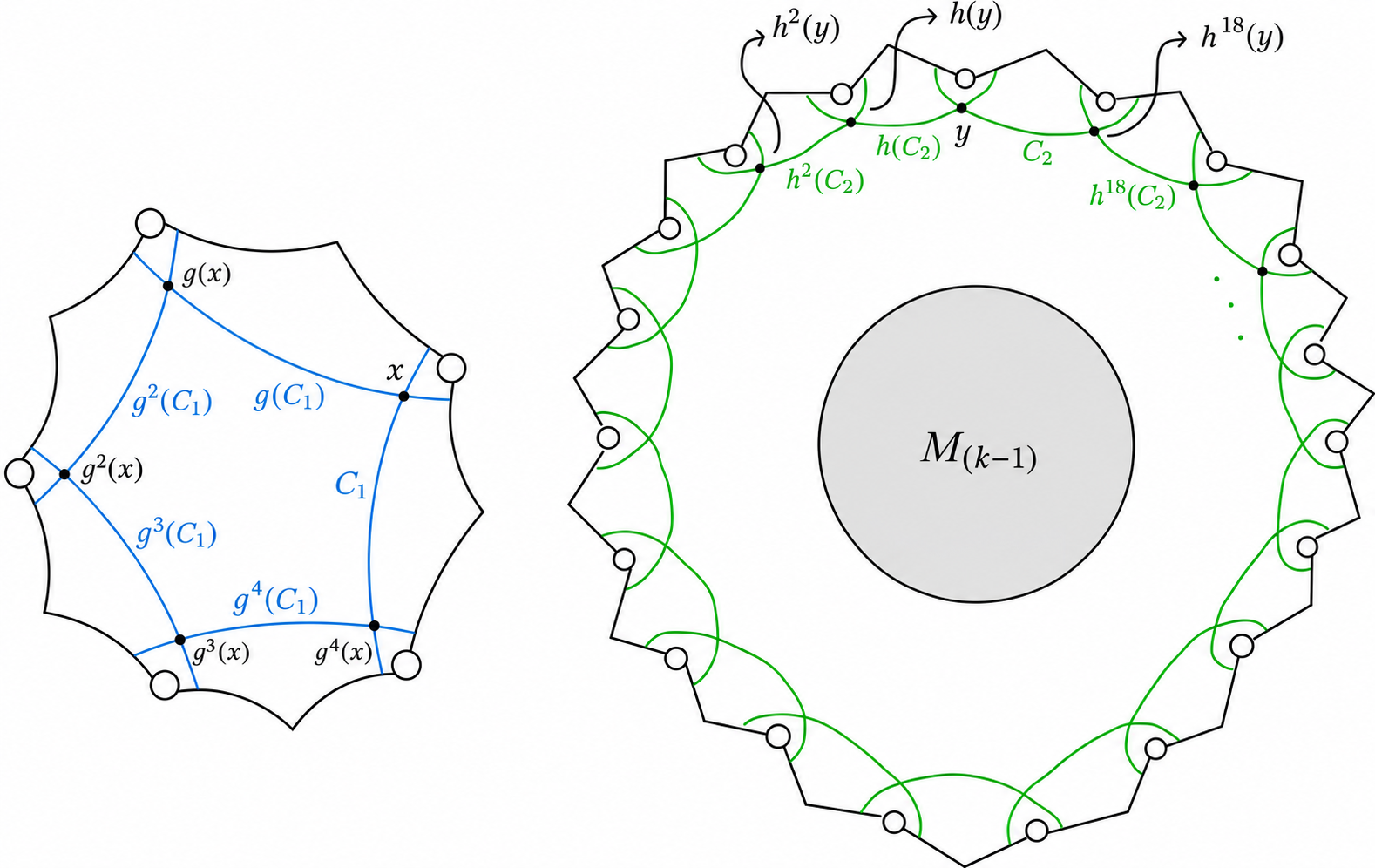}
%    \end{subfigure}
%%    \hfill
%    \begin{subfigure}[b]{0.5\textwidth}
%        \centering
%        \includegraphics[width=\linewidth]{p_gon_figure}
%    \end{subfigure}
    \caption{ Copies of $C_1$ and $C_2$ bounding surface regions}
    \label{fig:q-gon}
\end{figure}

We apply $\Z/p_k\Z$-action and obtain $p_k$-copies of $C_2$. Suppose $C_2$ has a vanishing winding number. By taking  surgeries and arguing as before, we obtain an analogous identity
$$ 1 \chi (M_{(k-1)}) + a \cdot \chi (M_{(k)}) =0.$$
When $k \neq 1$, both Euler-characteristics are negative, this gives a contradiction.
When $k=1$, $M_{(0)}$ may be defined as a disk, and hence $\chi (M_{(0)}) =1$. But $\chi(M_{(1)}) <-2$ when $(p_1,q_1) \neq (3,2)$ and
this gives the contradiction as well.

%In the case of $(p_k,q_k)=(3,2)$ (so $k=1$), both $\wind(C_1)$ and $\wind(C_2)$ are actually zero. 
Before we discuss the case of $(3,2)$, we make the following observation.
There are several possible choices of $\gamma_1$ by picking the different starting puncture in the $2q$-gon $Q_1$ and even in another $Q_i$. 
For example, in Figure \ref{fig:35}, there are two other choices for $\gamma_1$ by $2\pi/3, 4\pi/3$-rotations in $Q_1$.  
But the resulting $C_1$ would have the same winding number given by the homotopy formula.

Now, note that in the case of $q_k=2$, we may choose a particular $\gamma_1'$ in the planar model so that the curve $C_1'$ obtained from $\gamma_1'$ is isotopic to $C_2$. More precisely, we choose $\gamma_1'$ in $Q_{p_k}$ instead of $Q_1$. In particular, this implies that winding numbers for original $C_1$ and $C_2$ agree, and this common value is nonzero when $p_k\neq 3$ as shown above. 

Finally, when $(p_1,q_1)=(3,2)$, we show that $\wind(C_2)=0$. For this, we apply the $\Z/p_k\Z=\bzz/3\Z$-action to $C_2$ to obtain 3-copies of $C_2.$ As in the discussion above, by taking surgery at  intersection points, we have $$3\wind(C_2)=\chi(D^2)+\chi(M_{(1)})=1+(-1)=0.$$ Hence we conclude that $\wind(C_1)=\wind(C_2)=0.$
\end{proof}

\subsection{Constructing a vanishing cycle}
We define a geometric vanishing cycle $C$ from $C_1$ and $C_2$ as follows.
Recall that we have chosen $C_1$ and $C_2$ so that they intersect at one point as in the Figure \ref{fig:C1C2}.
Let $\wind(C_1), \wind(C_2)$ be winding numbers of $\xi_f$ along $C_1$ and $C_2$, and set $w_{12} = \gcd (\wind(C_1), \wind(C_2))$.
Set 
$$c_1 = \wind(C_2)/w_{12}, c_2 = -\wind(C_1)/w_{12} \in \mathbb{Z}.$$ 
\begin{definition}\label{def:C}
We take $|c_1|$ many disjoint parallel copies of $C_1$ in a small neighborhood of $C_1$ and similarly $|c_2|$ copies of $C_2$.
We may assume that these curves intersect minimally and transversely with each other.

Now, if $c_1$ (resp. $c_2$) is negative, then we take the orientation reversals of the copies for $C_1$ (resp. copies for $C_2$).
The surgery of these $|c_1|+|c_2|$ resulting curves at all of their intersection points produces a connected embedded curve, which we denote by $C$.  
\end{definition}
In the proof of Proposition \ref{prop:wnz}, we proved that when $q_k=2$, $\wind(C_1)=\wind(C_2)$. Hence in this case, it is enough to take a surgery of  two curves $C_1$ and $\overline{C_2}$ to obtain $C$.

\begin{lemma}
$C$ has a vanishing winding number, and hence a geometric vanishing cycle.  
\end{lemma}
\begin{proof}
Note that given two simple embedded curves, the winding number of the curve after surgery is the sum of their winding numbers.
The winding number along the copies of $C_1$ (resp. copies of $C_2$) is $(\wind(C_2)/w_{12}) \cdot \wind(C_1)$ (resp. $-(\wind(C_1)/w_{12})\cdot \wind(C_2)$) and they cancel out. $C$ cannot be separating since otherwise $C$ bounds a sub-surface,
and its winding number cannot vanish due to Lemma \ref{cor:PH}.
\end{proof}
By construction, homology class of $C$ equals $c_1[C_1]+c_2[C_2]$.
In later sections, we use $C$ with non-zero $c_1,c_2$ to prove certain generation results of homology.
In the case of $(p_1,q_1)=(3,2)$, both $C_1,C_2$ have vanishing winding numbers.
By taking a surgery of $C_1$ and $C_2$, we also have an embedded curve $C$ of vanishing winding number in the class $[C_1]+[C_2]$.
Therefore, the proofs will work even in the case of $(3,2)$.

\section{Monodromy eigenvectors from each rupture divisor}
Consider the rupture divisor $E_{R(k)}$, and denote its numerical data as $(N,\nu) = (N_k,\nu_k)$.
Let $C$ be the embedded graded oriented curve (i.e. has vanishing winding number) constructed in the last section, which is contained in $M_{R(k)}$.
Let $\xi=e^\frac{2\pi i}{N}$ which is an $N$-th root of unity.
\begin{thm}
The following linear combination $L(C) \in H_1(M;\C)$ is a monodromy eigenvector of eigenvalue $exp(-2\pi i \nu/N)$. 
$$L(C):=C+\xi^{\nu}\rho(C)+\cdots+\xi^{\nu(N-1)}\rho^{N-1}(C).$$
\end{thm}
 We give a proof in the last of the section.
It is immediate to check that  $\rho(L(C))= e^{-\frac{2\pi i\nu}{N}} \cdot L(C)$. Hence, it remains to show that $L(C)$ is non-zero.

Recall that $H_1(M)\simeq \oplus_{k=1}^s H_1(M_{p_k,q_k})^{I_k}$ from \eqref{eq:H1}. Let us choose one component $M_{p_k,q_k}$ that contains $C$.
Therefore, it is enough to show that sum of terms of $L(C)$ that lies in  this component  $M_{p_k,q_k}$ of $M_E$ does not vanish.
From the description of monodromy in Section \ref{sec:RA}, exactly  $\rho^l(C)$ when $l$ is a multiple of $I_k$ lies in the same connected component of
$M_E$ as $C$. Let us write $(p_k,q_k)$ by $(p,q)$.

On the other hand, for each Brieskorn-Pham Milnor fiber $M_{p,q}$ with relatively prime $p,q$, we have $H_1(M_{p,q}) \cong H_1(M_{p,q}, \partial  M_{p,q})$.
This follows from the long exact sequence of a pair, since  $H_2(M_{p,q}, \partial  M_{p,q}) \to H_1(\partial  M_{p,q})$ is an isomorphism.
Thus we may work with relative homology $H_1(M_{p,q}, \partial  M_{p,q})$ in the computations.

Let $\psi$ be the monodromy of single $(p,q)$ Brieskorn-Pham Milnor fiber, given by the weight action. Since $C$ lies in $M_{p,q} \subset M_{R(k)}$, 
we may set $\rho^{mI_k}(C) = \psi^m(C)$ for any $m$.  Hence, it is enough to show the non-vanishing of the following sum of $N/I_k=p_kq_k=pq$ terms from $L(C)$.
 \begin{proposition}\label{prop:f}
    $\Psi:=C+ \xi^{\nu I_k}\psi(C)+\cdots +\xi^{(pq-1)\nu I_k}\psi^{pq-1}(C) \neq 0$ in $H_1(M_{p,q};\mathbb{C})$.
\end{proposition}

Before we proceed, let us recall some basic linear algebra facts. Suppose a linear endomorphism $T:V \to V$ satisfies $T^m=\mathrm{Id}$ for $V=H_1(M_{p,q};\mathbb{Q})$. We write $V_\mathbb{C}=V \otimes_\mathbb{Q}\mathbb{C}$.
Then, $T$ is semi-simple and $V_\mathbb{C}$ admits a basis consisting of eigenvectors of $T$.
Since  $T^m=\mathrm{Id}$, all eigenvalues of $T$ are $m$-th roots of unity, and any complex conjugation of an eigenvalue is an eigenvalue.
A projection of $v$ to an eigenspace of eigenvalue $ \eta =exp(2\pi i a/m)$ is given by $$P_\eta(v)= \frac{1}{m} \sum_{k=0}^{m-1} \eta^{-k} T^k(v).$$
A vector $v \in V$ is called cyclic if $\{T^k(v)\}_{k\in \mathbb{N}}$ spans $V$.  If $v$ is cyclic and $\eta$ is eigenvalue, $P_\eta(v) \neq 0$. Otherwise
$P_\eta(T^l(v)) = T^l(P_\eta(v))=0$ for any $l$, and since $\{T^l(v)\}$ spans $V$, this gives $P_\eta=0$ and this contradicts that $\eta$ is an eigenvalue.

Therefore, in our setting, it is enough to show that $[C]$ is a cyclic vector and $\xi^{-\nu I_k} = exp(-2\pi i (\nu/pq))$ is an eigenvalue of $\psi$.
We will prove the following in Lemma \ref{lemma:span V}:
\begin{lemma} 
$[C]$ is a cyclic vector for $\psi_*$ and hence span $H_1(M_{p,q},\partial M_{p,q};\mathbb{Q})$.
\end{lemma}

It is known that for the monodromy $\psi$ of $M_{p,q}$, eigenvalues of $\psi_*$ are 
$$\{  exp\big(2\pi i (\frac{i}{p} + \frac{j}{q})\big) \mid 1 \leq i <p, 1 \leq j <q \}.$$
If $N$ and $\nu$ are relatively prime, then $pq$ and $\nu$ are relatively prime as well. Hence in this case
 $exp(-2\pi i \nu / pq)$ is an eigenvalue, $\Psi$ is non-zero and the theorem holds.

In general, let us first check when $exp(-2\pi i \nu / pq)$ becomes an eigenvalue.
\begin{lemma}
If $q \nmid \nu$ and $p \nmid \nu$, then  $exp(-2\pi i \nu / pq)$ is an eigenvalue of $\psi_*$.
\end{lemma}
%\begin{proof}
%We may write $\gcd(\nu,pq) = p'q'$ where $p=p'p''$ and $q=q'q''$ for natural numbers $p',p'',q',q''$.
%The assumption is equivalent to $q' \neq q$ and $p' \neq p$. Hence $p'' \neq 1, q'' \neq 1$.
%Let us write $\nu = \nu'' p' q'$. Then, $\gcd(\nu'', p''q'')=1$ and one may find integers $a'',b''$ such that
%$$\frac{\nu''}{p''q''} = \frac{a''}{p''} + \frac{b''}{q''} = \frac{a''p'}{p} + \frac{b''q'}{q}.$$
%One can check that this proves the claim. {\color{red} check sizes and maybe modulo integers??}
%\end{proof}
%
%
%\begin{lemma}
%If $p \nmid \nu$ and $q \nmid \nu$, then $\exp(-2\pi i \nu / pq)$ is an eigenvalue of $\psi_*$.
%\end{lemma}
\begin{proof}
Since $\gcd(p,q)=1$, there exist integers $a, b$ such that $\nu = aq + bp$, i.e.
\[
  \frac{\nu}{pq} = \frac{a}{p} + \frac{b}{q}.
\]
Reducing $\nu = aq + bp$ modulo $p$ gives $\nu \equiv aq \pmod p$. As $q$ is invertible
modulo $p$, the assumption $p \nmid \nu$ implies $p \nmid a$. Likewise $q \nmid \nu$ implies $q \nmid b$.
Hence $exp(2\pi i \nu / pq)$ is an eigenvalue of $\psi_*$ and so is $exp(-2\pi i \nu / pq)$.
%Let $a_0 \in \{1, \dots, p-1\}$ and $b_0 \in \{1, \dots, q-1\}$ be the residues of $-a$ modulo $p$
%and of $-b$ modulo $q$; they are non-zero because $p \nmid a$ and $q \nmid b$. Then
%\[
%  \exp\!\left(-\frac{2\pi i \nu}{pq}\right)
%  = \exp\!\left(-2\pi i\Big(\frac{a}{p} + \frac{b}{q}\Big)\right)
%  = \exp\!\left(2\pi i\Big(\frac{a_0}{p} + \frac{b_0}{q}\Big)\right),
%\]
%which is an eigenvalue of $\psi_*$.
\end{proof}

Hence, to prove the theorem, it is enough to prove that neither $q$ nor $p$ divides $\nu$.
We will find this contradiction using symplectic geometric ideas. Namely, if not, involved curves  should bound a polygon (possibly with genus in the interior) in the Milnor fiber. Then, the grading of Lagrangians and the Maslov index formula for polygons (possibly with genus) will provide the contradiction.

We start with the following easy lemma.
\begin{lemma}
\begin{enumerate}
\item Suppose $q$  divides $\nu$. Then $\big(exp(2\pi i \frac{\nu}{pq})\big)^p =1$.  
\item Suppose $p$ divides $\nu$.  Then $\big(exp(2\pi i \frac{\nu}{pq})\big)^q =1$.  
\end{enumerate}
\end{lemma}

Let us explain how this is related to the gradings of curves.

Let $E$ be a divisor with multiplicity $N$ and the log discrepancy $\nu$. 
Fix a point $p \in M_E$ in the radius zero Milnor fiber  away from the connecting regions $M_{E,F}$.  We can choose a fine (adapted) chart $U_X \subset X$ near $p$ following Proposition 4.2 and Proposition 7.4 of  \cite{BP} (Here $X$ is the embedded resolution of $f$).  
Let $(z,w)$ be the local coordinates of $U_X$ so that  $f(z,w)=z^N$ and $\pi^*(dx \wedge dy) =  z^{\nu-1}dz \wedge dw$ on $U_X$. Hence $$\pi^*(dx \wedge dy/ df) =\frac{1}{N}z^{\nu -N} dw.$$ For the map from the A'Campo space $\pi_A:A \to X$, we can take $U =\pi_A^{-1}(U_X)$, with local coordinates $(\theta, g, w)$ on $U$ where $\theta \in \mathbb{R}/\mathbb{Z}$ is the angular parameter of $z$. Here $g=0$ corresponds to the radius zero part.
The  $m$-th iterate monodromy map $\rho^m$ in $U$ is explicitly given by $\theta \mapsto \theta + \frac{m}{N}$. (see equation (119) of \cite{BP}).

In our case of $N=pqI_k$, the action of monodromy $\rho^{mI_k}$ on $\pi^* \Omega$ on on $U_X$ away from $z=0$ is given by
$$(\rho^{mI_k})^* \pi^*(dx \wedge dy/ df) = exp(2\pi i\frac{\nu}{pq})^m \pi^*(dx \wedge dy/ df) $$
Recall that $C$ is gradable if the phase function $\theta_C\colon C\rightarrow S^1$ has a lift $\widetilde{\theta}_C: C\rightarrow \mathbb{R}$.
\begin{lemma}
    \label{lemma:Preserving omega}
    Suppose $C$ lies in $M_E$ away from the connecting regions. Suppose  $m$ satisfies $exp(2\pi i\frac{\nu}{pq})^m =1$.
    For any grading function $\widetilde{\theta}_C: C \to \mathbb{R}$ of $C$, grading function of $\rho^{mI_k}(C)$ can be taken as a pull-back of $\widetilde{\theta}_C$. Namely,
    $$\widetilde{\theta}_{\rho^{mI_k}(C)} = (\rho^{-mI_k})^* \widetilde{\theta}_C :  \rho^{mI_k}(p) \mapsto \widetilde{\theta}_C(p)$$
\end{lemma}
\begin{proof}
Recall that the grading of the radius zero fiber is obtained via isotopy from that of a small radius.
From the local description above, on each fine chart $U_X$, we have $(\rho^{mI_k})^* (\pi^* \Omega) = \pi^*\Omega$. Hence, we can pull-back the grading function of $L$ to define the grading function of $\rho^{mI_k}(L)$.
\end{proof}
%Note that the non-trivial common divisor $t = \gcd(\nu, N)$ allows such $N' <N$. The above lemma holds also for any multiples of $N'$, hence for all powers of $\Psi$ as well.

Now, let us prove the Proposition \ref{prop:f}. We use the notation $(p_k,q_k)$ instead of $(p,q)$ from now on.
%\begin{proof}[proof of Proposition \ref{prop:f}]
%We may divide this into three cases: (1) $d$ divides $p_k$, (2) $d$ divides $q_k$, and (3) the remaining cases of $d \nmid p_k, d\nmid q_k$.
 \subsection{Proof of $q_k \nmid \nu$.}
 On the contrary, suppose $q_k \mid \nu$ and hence $\big(exp(2\pi i \frac{\nu}{p_kq_k})\big)^{p_k} =1$.
Note that a power of $\psi^{p_k}$ corresponds to the element $g:=(0,1)\in\bzz_{p_k}\oplus \bzz_{q_k}$. 
Let $G \cong \Z/q_k\Z$ be the subgroup of $\Z/p_k\Z \oplus \Z/q_k\Z$ generated by $g$. Note that $C_1$ intersects $g(C_1)$ at one point,  say $x$ inside $2q_k$-gon $Q_1$. Since $C$ is made out of copies of $C_1$ and $C_2$, we can choose $C$ so that $C$ intersects $g(C)$ at the same point, and denote it by $x$ as well. Then $g^i(C)$ intersects $g^{i+1}(C)$ at $g^i(x)$.  Note that the curves $C, g(C),\dots, g^{q_k-1}(C)$ bound the $q_k$-polygon in $Q_1$ as illustrated in Figure \ref{fig:q-gon} (left), whose vertices are $x, g(x), \cdots, g^{q_k-1}(x)$
      
      Since $g$-actions are given by iterates of $\psi^{p_k}$, we can apply  Lemma \ref{lemma:Preserving omega} to equip the curves $C, g(C),\dots, g^{q_k-1}(C)$ the grading functions that are related by pull-back operations.   Then,  $x$ as a generator of $CF^\bullet(C,g(C))$ has an integral degree, coming from the chosen grading of $C$ and $g(C)$. Namely 
      $$|x|=\lceil\widetilde{\theta}_{g(C)}(x)-\widetilde{\theta}_C(x)\rceil \in \mathbb{Z}.$$  The degree at the intersection point $g^j(x)\in g^j(C)\cap g^{j+1}(C)$ as a generator of $CF^\bullet(g^j(C),g^{j+1}(C))$ for $ j=0,\dots q_k-1$ is determined similarly. From our choice of gradings on these curves,  these interaction points $x,g(x),\cdots,g^{q_k-1}(x)$ have the same degree, and from the orientations, the degree should be an odd integer.
         $$|x|=|g(x)|=\cdots=|g^{q_k-2}(x)|=|g^{q_k-1}(x)|.$$

Now, we derive a contradiction using the Maslov index formula  \eqref{eq:index} of the $q_k$-polygon whose vertices are $x, g(x), \cdots, g^{q_k-1}(x)$:
$$(q_k-1)|x|+2- (q_k-1)=1-|x|.$$ 
Then $|x|=\frac{q_k-2}{q_k}$ cannot be an integer unless $q_k=2$ with $|x|=0$.  This contradicts the fact that the degree $|x|$ is an odd integer.
(The degree is by definition an integer, and considering orientations of curves, the intersection should be odd).
\subsection{Proof of $p_k \nmid \nu$.}
On the contrary, suppose $p_k \mid \nu$ and hence $\big(exp(2\pi i \frac{\nu}{p_kq_k})\big)^{q_k} =1$.
     In this case,  a power of $\psi^{q_k}$ corresponds to the element $h:=(1,0)\in\bzz_{p_k}\oplus\bzz_{q_k}$.  Note that $C_2$ intersects $h(C_2)$ at one point, say $y$ inside $2p_k$-gon $P_1$.  We can argue as in the previous case and find that the curves $C, h(C),\dots, h^{p_k-1}(C)$ are graded such that 
      $$|y|=|h(y)|=\cdots=|h^{p_k-1}(y)|, $$ and the curves bound a $p_k$-gon with a real blowup at the center, where one component of $M_{(k-1)}$ is glued. See Figure \ref{fig:q-gon} (right).
  Let $g_{k-1}$ be  the genus of this one component of $M_{(k-1)}$.  
  The Maslov index formula \eqref{eq:indexg} in this case is given by 
   $$(p_k-1)|y|+3-p_k-4g_{k-1}=1-|y|$$
   or equivalently, 
   $$|y|=1+\frac{4g_{k-1}-2}{p_k}.$$
  The following claim will give a contradiction.
  
        \textbf{Claim:} $\frac{4g_{k-1}-2}{p_k}\notin\bzz$.
        \begin{proof}[proof of claim]
        For the case $k=1$, we set $g_{k-1}=0$ and we have the claim since $p_k > 2$.
        For the case $k >1$, we have the following identity from  the A'Campo's topological description of the Milnor fiber  in Section \ref{sec:RA}:
$$         2g_{k-1}= (p_{k-1}-1)(q_{k-1}-1)+q_{k-1}(p_{k-2}-1)(q_{k-2}-1)+\cdots+q_{k-1}\cdots q_2(p_1-1)(q_1-1).$$
         Moreover,    from $p_i = m_i - m_{i-1}q_i + p_{i-1}q_{i-1}q_i$ in Definition \ref{defn:pq}, 
we have  
         $$ p_i > p_{i-1}q_{i-1}q_i.$$
       Hence we have
            \begin{align*}
             0 & < \frac{4g_{k-1}-2}{p_k}  \\
            	&=\frac{2 \big[(p_{k-1}-1)(q_{k-1}-1)+q_{k-1}(p_{k-2}-1)(q_{k-2}-1)+\cdots+q_{k-1}\cdots q_2(p_1-1)(q_1-1)  \big]-2}{p_k}\\
		&=\frac{2\big[(p_{k-1}q_{k-1}-p_{k-1})+q_{k-1}(p_{k-2}q_{k-2}-p_{k-2})+\cdots+q_{k-1}\cdots q_2(p_1q_1-p_1-q_1)\big]}{p_k}\\
		&\leq \frac{2(p_{k-1}q_{k-1}-p_1-q_1)}{p_k}\\
		&<\frac{2p_{k-1}q_{k-1}}{p_k}=\frac{2p_{k-1}q_{k-1}q_k}{p_kq_k}<\frac{2}{q_k}\leq 1.
          \end{align*}
          \end{proof}     

\section{A root of Bernstein-Sato polynomial}
We relate our construction to the proof by Loeser \cite{Loe}. We first make the following observation.
\begin{lemma}
The homology $H_1(M;\mathbb{Q})$ of the Milnor fiber of an isolated irreducible plane curve singularity has a basis consisting of geometric vanishing cycles each of which are contained in one of the rupture divisors.
\end{lemma}

\begin{proof}
Recall from \eqref{eq:H1} that $H_1(M)\simeq \oplus_{i=1}^s H_1(M_{p_i,q_i})^{\oplus I_i}$.  For the constructed geometric vanishing cycle $L_i$ for each $i$-th rupture divisor $E_{R(i)}$, the claim is that monodromy images  $\rho^k(L_i)$'s for each $i$ and $0 \leq k < N_{R(i)}$ can span all homology classes over $\mathbb{Q}$.
From the decomposition, It is enough to argue for $L_i$ in a single factor $M_{p_i,q_i}$ with the monodromy $\rho$ of the Brieskorn-Pham polynomial $F_{p_i,q_i}$.
Since we have an isomorphism $H_1(M_{p,q}) \to H_1(M_{p,q},\partial M_{p,q})$ when $p,q$ are relatively prime,  we may show the generation in relative homology. This has an advantage that generators and relations are easier to describe, and also relative homology classes of  $C_1$ and $C_2$ are easy to handle (the parts that  winds around the boundary can be essentially ignored).
For example we see that $[C_1]=-[a_1^2]$ and $[C_2]=[a_{p_k}^1]$ in $H_1(M_{p_k,q_k})$ in the notation of Section \ref{sec:app}.
Now, we apply the lemma \ref{lemma:span V} to obtain the claim since the monodromy image of a vanishing cycle is again a vanishing cycle.
\end{proof}

Using the above, we prove
\begin{proposition}\label{prop:bs}
For the geometric vanishing cycle $L$ constructed in $M_E$, one of the Lagrangian $\{\rho^k(L) \mid 0 \leq k \leq N-1\}$ satisfies the conjecture \ref{conj} (C).
\end{proposition}
\begin{proof} 
Loeser showed that for each rupture divisor $E_i$, there exist a homology class $\delta(t) \in H_1(f^{-1}(t) \cap B_\epsilon(0);\mathbb{C}), t \neq 0$ such that
 \begin{equation}\label{eq:lst}
 \int_{\delta(t)} \frac{dx \wedge dy}{df} = c t^{-1 + \nu_i/N_i} + o( t^{-1 + \nu_i/N_i}), c \neq 0.
 \end{equation}
 The homology class $\delta(t)$ is constructed from the covering $M_{E_i} \to F_0 \to \mathbb{P}^1 \setminus S$.
 Here $S \in  \mathbb{P}^1 \cong E$ are 3 points where $E_i$ intersects other three divisors $E_j$, and $F_0 \to \mathbb{P}^1 \setminus S$ is a covering corresponding to the local system $\mathcal{L}$ on $\mathbb{P}^1 \setminus S$, whose monodromy around $S$ is given by $exp(2\pi i \frac{\nu_i}{N_i})^{-N_j}$.
Using the theory of Deligne-Mostow, non-vanishing of the integral \eqref{eq:lst} is proved, first  for a twisted cycle in $H_1(\mathbb{P}^1 \setminus S, \mathcal{L})$,
which can be lifted to a non-zero class in $H_1(F_0;\mathbb{C})$, 
and as $H_1(M_{E_i};\mathbb{C}) \to H_1(F_0;\mathbb{C})$ is surjective, we have a class in $M_{E_i}$ on which the integral \eqref{eq:lst} is non-zero.

On the other hand, for each component $E_j$ meeting the rupture divisor $E_i$, set
 $\alpha_{ij}=\nu_j-\frac{\nu_i}{N_i}N_j$.
By Loeser's inequalities \cite{Loe},
we have $-1<\alpha_{ij}<1$. Moreover, in the irreducible case,  numerical ratios between adjacent divisors are distinct
\cite{Veys}, so $\alpha_{ij}\neq 0$. Hence $\alpha_{ij}\notin\mathbb{Z}$.
Hence local monodromy of $\mathcal{L}$ around each punctures of $\mathbb{P}^1 \setminus S$, given by $e^{2\pi i\alpha_{ij}}$ is not equal to one,
and  peripheral loops winding each puncture  can not become twisted cycles in $H_1(\mathbb{P}^1 \setminus S, \mathcal{L})$. 

Moreover, the integral \eqref{eq:lst} over the lifts of  peripheral loops of punctures can be shown to be zero:
The holomorphic form $\Omega = \frac{dx \wedge dy}{df}$ on an adapted chart on $E_{ij}$ can be written as $w^{\alpha_{ij}-1}h(w)dw$ for a holomorphic function $h(w)$
(Here $w$ is a coordinate on $E_i^\circ$).
One can check that on any branched covering of $w$-plane, the residue around the origin is always zero since $\alpha_{ij}$ is not integral.

We pick a connected component of $M_{E_i}$ and denote it by $M_{E_i,0}$, which is diffeomorphic to Brieskorn-Pham Milnor fiber $M_{p,q}$ with real blowups at fixed points. 
From the above discussion, the non-triviality of integral of $\Omega$ on $H_1(M_{E_i};\mathbb{C})$ descends to that on $H_1(M_{p,q};\mathbb{C})$.

Now, we have shown that $\rho^{mI_k}(C)$ generate the homology of $H_1(M_{p,q};\mathbb{Q})$, and hence  $H_1(M_{p,q};\mathbb{C})$.
Hence for some $\rho^k(C)$, the integral  \eqref{eq:lst} on it has a non-zero coefficient of $t^{-1 + \nu_i/N_i}$ in the expansion.

On the other hand, from the local expressions of adapted charts, the asymptotic exponent of the integral on $\rho^k(C)$ should be at least $-1+\nu_i/N_i$. This proves the proposition.
\end{proof}

\section{Appendix: Brieskorn-Pham Milnor fiber}\label{sec:app}
For readers convenience, we give basic facts on relative homology of $M_{p,q}$.
\begin{lemma}
$H_1(M_{p,q},\partial M_{p,q},\mathbb{Z})$ is generated by $[a_i^j]$ for $i=1,\dots p$, $j=1,\dots,q$ with relations
$$\sum_{j=1}^q [a_i^j]=0, \;\textrm{for all}\; i, \quad \sum_{i=1}^p [a_i^j]=0 \;\textrm{for all}\; j.$$
\end{lemma}
 \begin{proof}
To do this, recall that $M_{p,q}$ can be represented as the union of `$p$ copies of $2q-$gons' (or `$q$ copies of $2p-$gons'), and as before, we denote these $2q-$gons by $Q_1,\dots,Q_p$ in counterclockwise, and these $2p-$gons by $P^1,\dots, P^q$ also in counterclockwise. See the section \ref{Combinatorial Brieskorn-Pham Milnor fiber}.

For each $2q$-gon $Q_i$, we consider a convex curvilinear $q$-gons obtained by connecting $q$ boundary circles. We label the edges of this $q$-gon by $a_i^1,a_i^2,\dots, a_i^q$ in counterclockwise order, starting with the side contained in $P_1.$ And regard each of them as an oriented curve with the corresponding direction (in which the superscript increases). Let $X_1$ be the union of the interior of these $p$ convex curvilinear $q$-gons. Similarly, for each $P^j$, consider a convex curvilinear $p$-gons obtained by connecting $p$ boundary circles and label each edge as $b_1^j,b_2^j,\dots,b_p^j$ in counterclockwise order, starting with the side contained in $Q_1$, and give the orientation each of them as above. See the figure \ref{fig:relative homology} which is about $(5,3)$ Brieskorn-Pham type singularity. Here, we easily see that $[a_i^j]=-[b_i^j]$ in $H_1(F_{p_k,q_k},\partial F_{p_k,q_k})$. Moreover, we have
        
\begin{enumerate}[label=(\arabic*)]
    \item $H_1(X_1,X_1\cap \partial M_{p,q}) = \bigoplus_{i=1}^p(\langle [a_i^1],\dots,[a_i^q]\rangle/\sum_{j=1}^q [a_i^j]=0)$            \item $H_1(X_2,X_2\cap \partial M_{p,q}) = \bigoplus_{j=1}^q(\langle [b_1^j],\dots,[b_p^j]\rangle/\sum_{i=1}^p [b_i^j]=0)$
    \item $H_1(X_1\cap X_2,X_1\cap X_2\cap M)=\bigoplus_{j=1}^q\bigoplus_{i=1}^p\langle [a_i^j]\rangle$
\end{enumerate}

\begin{figure}
    \centering        \includegraphics[width=0.8\linewidth]{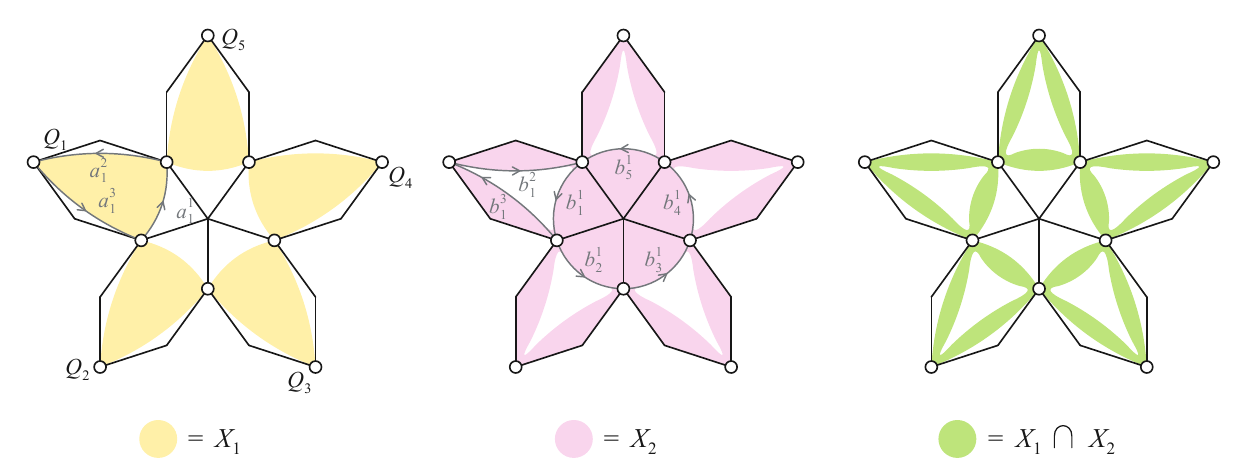}
    \caption{$X_1,X_2$ and $X_1\cap X_2$ of $(5,3)$ Brieskorn-Pham singularity}
    \label{fig:relative homology}
\end{figure}
Lemma now follows from the Mayer-Vietoris sequence $$\rightarrow H_1(X_1\cap X_2,X_1\cap X_2\cap M)\rightarrow H_1(X_1,X_1\cap \partial M)\oplus H_1(X_2,X_2\cap \partial M)\rightarrow H_1(M,\partial M)\rightarrow 0.$$ 
\end{proof}

 Let $\psi_*$ be the monodromy map on $H_1$ of the Brieskorn-Pham Milnor fiber $M_{p,q}$. It satisfies $(\psi_*)^{pq}=1$,  and hence $\psi_*$ is diagonalizable over $\mathbb{C}$. 
Note that $\psi_* [a_i^j] = [a_{i+1}^{j+1}]$ where lower and upper indices are modulo $p$ and $q$.
If $p,q$ are relatively prime, then $[a_1^1]$ is a cyclic vector and so is any $[a_i^j]$.
 Hence $\{\psi_*^k([a_p^1])\}_{k=1}^{(p-1)(q-1)}$ spans $H_1$.

Recall that we have $[C] = c_1[C_1] + c_2[C_2]$ for some non-zero integers $c_1,c_2$, where $[C_1]=-[a_1^2]$, and $[C_2]=[a_{p}^1]$. Note that $\psi_*[C_2] = -[C_1]$

\begin{lemma} \label{lemma:span V}
$[C]$ is a cyclic vector and hence span $H_1(M_{p,q},\partial M_{p,q};\mathbb{Q})$.
\end{lemma}
\begin{proof}
$[C]$ may be written as  $(-c_1\psi_* + c_2 \mathrm{Id}) ([a_{p}^1])$.
It is known that eigenvalues of $\psi_*$ are $\{  exp\big(2\pi i (\frac{i}{p} + \frac{j}{q})\big) \mid 1 \leq i <p, 1 \leq j <q \}$.
One may check $\pm 1$ are not realized as eigenvalues as $p,q$ are relatively prime. Hence, a rational number $\frac{c_1}{c_2}$ is not an eigenvalue and
hence  $(-c_1\psi_* + c_2 \mathrm{Id})$ is invertible. Since $[a_{p}^1]$ is a cyclic vector for $\psi_*$, and $\psi_*$ commutes with  $(-c_1\psi_* + c_2 \mathrm{Id})$,
$[C]$ is a cyclic vector as well.
\end{proof}

%
%Let $V= H_1(M_{p,q},\partial M_{p,q};\mathbb{Q})$.
%Since $p,q$ are relatively prime, $\{(\rho_*)^k([a_{p}^1])\mid k\in \mathbb{N}\}$ spans $V$.
%And since $v=(c_1\rho_* + c_2 \mathrm{Id}) ([a_{p}^1])$,
%the set $\{ v, \rho_*(v), \rho_*^2(v), \cdots \}$ equals $(c_1\rho_* + c_2 \mathrm{Id})(V)$. Hence, it is enough to show that $(c_1\rho_* + c_2 \mathrm{Id})$
%or  $(\rho_* + \frac{c_2}{c_1}  \mathrm{Id})$ is invertible. 
%We check that the eigenvalue $\rho_*$ cannot be $\pm 1$.
%Since $p,q$ relatively prime, we may assume (by changing the role of $p,q$ in the proof below) that $q$ is odd.
%From the linear relations of $V$, note that $\sum_{i=0}^{q-1} \rho_*^{pi}: V \to V$ is a zero map.
%But $\sum_{i=0}^{q-1} 1^{pi} = q$, and $\sum_{i=0}^{q-1} (-1)^{pi}$ equals $q$ when $p$ is even, and equals $1$ when $p$ is odd. Both are not zero and this implies the claim.
%
%
%
%
%\begin{proof}
%We fix a basis given by $[a_i^j]$ for $i=1,\cdots,p-1$ and $j=1,\cdots,q-1$. 
%Then  elements $[a_p^2]$ and $[a_1^q]$  in this basis contains the element $[a_1^2]$ from the linear relations.
%In  \eqref{eq:00},  the basis element $[a_1^2]$ appears 6 times, when $l=0$ and $l=1$, $l_0, l_0+1, l_1,l_1+1$.
%Here $l_0=pq-q$, and $l_1=pq-p$ so that $\rho^{l_0}_*[a_1^2]=a_p^2, \rho^{l_1}_*[a_1^2]=a_1^q$.
%The coefficient of $[a_1^2]$ in the sum \eqref{eq:00} is non-zero since it equals 
%$$(c_1 - exp(2\pi i \nu/pq) c_2) (1 - exp(-2 \pi i \nu q/pq) - exp(-2 \pi i \nu  p /pq))).$$
%\end{proof}

\bibliographystyle{amsalpha}
\bibliography{RyujiSing}

@article{BBLN,
  title={Cohomology of contact loci},
  author={Budur, Nero and de Bobadilla, Javier Fern{\'a}ndez and L{\^e}, Quy Thuong and Nguyen, Hong Duc},
  journal={Journal of Differential Geometry},
  volume={120},
  number={3},
  pages={389--409},
  year={2022},
  publisher={Lehigh University}
}

@article{estrov,
  title={The monodromy conjecture for high order poles, and norms of residue antiderivatives},
  author={Esterov, Alexander},
  journal={arXiv preprint arXiv:2610.22111},
  year={2026}
}

@article{CJK,
  title={Geometric models of simple {L}ie algebras via singularity theory},
  author={Cho, Cheol-Hyun and Jeong, Wonbo and Kim, Beom-Seok},
  journal={arXiv preprint arXiv:2507.22836},
  year={2025}
}

@incollection{veysintro,
  title={Introduction to the monodromy conjecture},
  author={Veys, Willem},
  booktitle={Handbook of Geometry and Topology of Singularities VII},
  pages={721--765},
  year={2025},
  publisher={Springer}
}

@inproceedings{Ko,
  title={Homological algebra of mirror symmetry},
  author={Kontsevich, Maxim},
  booktitle={Proceedings of the International Congress of Mathematicians: August 3--11, 1994 Z{\"u}rich, Switzerland},
  pages={120--139},
  year={1995},
  organization={Springer}
}

@article{Sgr,
  title={Graded {L}agrangian submanifolds},
  author={Seidel, Paul},
  journal={Bulletin de la Soci{\'e}t{\'e} Math{\'e}matique de France},
  volume={128},
  number={1},
  pages={103--149},
  year={2000}
}

@article{denef1992caracteristiques,
  title={Caract{\'e}ristiques d’{E}uler-{P}oincar{\'e}, fonctions z{\^e}ta locales et modifications analytiques},
  author={Denef, Jan and Loeser, Fran{\c{c}}ois},
  journal={Journal of the American Mathematical Society},
  volume={5},
  number={4},
  pages={705--720},
  year={1992}
}

@article{Mal84,
  title={Sur les polyn{\^o}mes de {I}.{N}. {B}ernstein},
  author={Malgrange, Bernard},
  journal={S{\'e}minaire Goulaouic-Schwartz},
  pages={1--10},
  year={1973}
}

@article{Mal83,
  title={Polyn{\^o}mes de {B}ernstein-{S}ato et cohomologie {\'e}vanescente},
  author={Malgrange, Bernard},
  journal={Ast{\'e}risque},
  volume={101},
  number={102},
  pages={243--267},
  year={1983}
}

@inproceedings{Kvanishing,
  title={Vanishing cycle sheaves and holonomic systems of differential equations},
  author={Kashiwara, Masaki},
  booktitle={M. Raynaud and T. Shioda (Eds.), Algebraic Geometry},
  year={1983},
  organization={Springer}
}

@incollection{igusa88,
  title={B-functions and p-adic integrals},
  author={Igusa, Jun-ichi},
  booktitle={Algebraic Analysis},
  pages={231--241},
  year={1988},
  publisher={Elsevier}
}

@article{Loemotivic,
  title={Motivic {I}gusa zeta functions},
  author={Denef, Jan and Loeser, Fran{\c{c}}ois},
  journal={Journal of Algebraic Geometry},
  volume={410},
  pages={505-537},
  year={1998}
}

@article{BP,
  title={Symplectic monodromy at radius zero and equimultiplicity of $\mu$-constant families},
  author={Fern{\'a}ndez de Bobadilla, Javier and Pe{\l}ka, Tomasz},
  journal={Annals of Mathematics},
  volume={200},
  number={1},
  pages={153--299},
  year={2024},
  publisher={Department of Mathematics, Princeton University Princeton, New Jersey, USA}
}

@article{de2023arc,
  title={The arc-{F}loer conjecture for plane curves},
  author={de la Bodega , Javier and Poza, Eduardo de Lorenzo},
  journal={arXiv preprint arXiv:2308.00051},
  year={2023}
}

@article{Veys,
  title={Determination of the poles of the topological zeta function for curves},
  author={Veys, Willem},
  journal={Manuscripta mathematica},
  volume={87},
  number={1},
  pages={435--448},
  year={1995},
  publisher={Springer}
}

@article{bud22,
  title={Monodromy conjecture for log generic polynomials},
  author={Budur, Nero and van der Veer, Robin},
  journal={Mathematische Zeitschrift},
  volume={301},
  number={1},
  pages={713--737},
  year={2022},
  publisher={Springer}
}

@article{bud11,
  title={The monodromy conjecture for hyperplane arrangements},
  author={Budur, Nero and Musta{\c{t}}{\u{a}}, Mircea and Teitler, Zach},
  journal={Geometriae Dedicata},
  volume={153},
  number={1},
  pages={131--137},
  year={2011},
  publisher={Springer}
}

@article{bla23,
  title={Monodromy conjecture for semi-quasihomogeneous hypersurfaces},
  author={Blanco, Guillem and Budur, Nero and van der Veer, Robin},
  journal={Mathematische Nachrichten},
  volume={296},
  number={4},
  pages={1394--1403},
  year={2023},
  publisher={Wiley Online Library}
}

@article{Loe,
  title={Fonctions D'{I}gusa p-adiques et Polynomes de {B}erstein},
  author={Loeser, Fran{\c{c}}ois},
  journal={American Journal of Mathematics},
  volume={110},
  number={1},
  pages={1--21},
  year={1988},
  publisher={JSTOR}
}

@article{Loe90,
  title={Fonctions d'{I}gusa p-adiques, polyn{\^o}mes de {B}ernstein, et poly{\`e}dres de {N}ewton.},
  author={Loeser, Fran{\c{c}}ois},
  journal={Journal für die reine und angewandte Mathematik},
    volume={412},
    pages={75--96},
  year={1990},}

@article{McLean_2019,
   title={{F}loer cohomology, multiplicity and the log canonical threshold},
   volume={23},
   ISSN={1465-3060},
   url={http://dx.doi.org/10.2140/gt.2019.23.957},
   DOI={10.2140/gt.2019.23.957},
   number={2},
   journal={Geometry \& Topology},
   publisher={Mathematical Sciences Publishers},
   author={McLean, Mark},
   year={2019},
   month=apr, pages={957–1056} }

@inproceedings{oka2010introduction,
  title={Introduction to plane curve singularities. Toric resolution tower and {P}uiseux pairs},
  author={Oka, Mutsuo},
  booktitle={Arrangements, Local Systems and Singularities: CIMPA Summer School, Galatasaray University, Istanbul, 2007},
  pages={209--245},
  year={2010},
  organization={Springer}
}

@article{CCJ,
  title={Berglund-{H}\"ubsch mirrors of invertible curve singularities via {F}loer theory},
  author={Cho, Cheol-Hyun and Choa, Dongwook and Jeong, Wonbo},
  journal={arXiv preprint arXiv:2410.14678},
  year={2024}
}

@book{brieskorn2012plane,
  title={Plane Algebraic Curves: Translated by {J}ohn {S}tillwell},
  author={Brieskorn, Egbert and Kn{\"o}rrer, Horst},
  year={2012},
  publisher={Springer Science \& Business Media}
}

@article{AC1,
  title={Sur la monodromie des singularit{\'e}s isol{\'e}es d'hypersurfaces complexes},
  author={A'Campo, Norbert},
  journal={Inventiones mathematicae},
  volume={20},
  pages={147--169},
  year={1973},
  publisher={Springer-Verlag}
}

@book{Wall,
  title={Singular points of plane curves},
  author={Wall, Charles Terence Clegg},
  volume={63},
  year={2004},
  publisher={Cambridge University Press}
}

@article{AC2,
  title={La fonction zeta d'une monodromie},
  author={A'Campo, Norbert},
  journal={Commentarii Mathematici Helvetici},
  volume={50},
  pages={233--248},
  year={1975},
  publisher={Springer}
}

@inproceedings{Le03,
  title={Plane curve singularities and carousels},
  author={Tr{\'a}ng, L{\^e} Dung},
  booktitle={Annales de l'Institut Fourier},
  volume={53},
  number={4},
  pages={1117--1139},
  year={2003}
}

@article{Brau,
  title={Zur Geometrie der Funktionen zweier komplexen Ver{\"a}nderlichen III, IV},
  author={Brauner, K},
  journal={Abh. Math. Sem. Univ. Hamburg},
  volume={6},
  pages={8--54},
  year={1928}
}

@article{CS,
  title={Vanishing cycles, plane curve singularities and framed mapping class groups},
  author={Portilla Cuadrado, Pablo and Salter, Nick},
  journal={Geometry \& Topology},
  volume={25},
  number={6},
  pages={3179--3228},
  year={2021},
  publisher={Mathematical Sciences Publishers}
}

@article{rodrigues2001holomorphy,
  title={Holomorphy of {I}gusa’s and topological zeta functions for homogeneous polynomials},
  author={Rodrigues, Bart and Veys, Willem},
  journal={Pacific Journal of Mathematics},
  volume={201},
  number={2},
  pages={429--440},
  year={2001},
  publisher={Mathematical Sciences Publishers}
}

@inproceedings{bartolo2002monodromy,
  title={Monodromy conjecture for some surface singularities},
  author={Bartolo, E Artal and Cassou-Nogu{\`e}s, Pierre and Luengo, Ignacio and Hern{\'a}ndez, A Melle},
  booktitle={Annales Scientifiques de l’Ecole Normale Sup{\'e}rieure},
  volume={35},
  number={4},
  pages={605--640},
  year={2002},
  organization={Elsevier}
}

@article{lemahieu2009zeta,
  title={Zeta functions and monodromy for surfaces that are general for a toric idealistic cluster},
  author={Lemahieu, Ann and Veys, Willem},
  journal={International Mathematics Research Notices},
  volume={2009},
  number={1},
  pages={11--62},
  year={2009},
  publisher={Oxford University Press}
}

@article{lemahieu2011monodromy,
  title={Monodromy conjecture for nondegenerate surface singularities},
  author={Lemahieu, Ann and Van Proeyen, Lise},
  journal={Transactions of the American Mathematical Society},
  volume={363},
  number={9},
  pages={4801--4829},
  year={2011}
}

\end{document}